\documentclass[11pt,reqno]{amsart}

\usepackage[utf8]{inputenc} 
\usepackage{appendix}
\usepackage{a4wide}
\usepackage{cancel}

\usepackage[colorlinks=true,urlcolor=blue,
citecolor=red,linkcolor=blue,linktocpage,pdfpagelabels,
bookmarksnumbered,bookmarksopen]{hyperref}
\usepackage{amsfonts}
\usepackage{amssymb}
\usepackage{mathrsfs}
\usepackage{dutchcal} 
\usepackage{dsfont}
\usepackage{bbm}
\usepackage{latexsym}
\usepackage{bm}

\usepackage{amsmath}
\usepackage{amsthm}
\usepackage{mathtools}
\mathtoolsset{showonlyrefs} 
\usepackage{pdfsync}
\usepackage{graphicx}
\usepackage{epsfig}
\usepackage{subfig}

\usepackage{tikz}
\usepgflibrary{patterns}
\usepgflibrary[patterns]
\usetikzlibrary{patterns}
\usetikzlibrary[patterns]

\usepackage{a4wide}
\usepackage{geometry}
\usepackage{color}
\usepackage{xcolor}
\usepackage{microtype}
\usepackage{caption}
\usepackage{url}
\usepackage{varioref}
\usepackage{verbatim}

\usepackage{hyperref}

\usepackage[font=small,format=hang,labelfont={sf,bf}]{caption}

\theoremstyle{plain}
\newtheorem{theorem}{Theorem}[section]
\newtheorem{lemma}[theorem]{Lemma}
\newtheorem{proposition}[theorem]{Proposition}
\newtheorem{corollary}[theorem]{Corollary}
\newtheorem{definition}[theorem]{Definition}
\newtheorem{remark}[theorem]{Remark}

\newtheorem{example}[theorem]{Example}

\numberwithin{equation}{section}

\definecolor{ddorange}{rgb}{1,0.5,0}
\definecolor{ddcyan}{rgb}{0,0.2,1.0}

\renewcommand{\div}{\mathrm{div}}
\newcommand{\pa}{\partial}
\newcommand{\eps}{\varepsilon}

\newcommand{\mrestr}{%
	\,\raisebox{-.127ex}{\reflectbox{\rotatebox[origin=br]{-90}{$\lnot$}}}\,%
}

\newcommand{\numberset}{\mathbb}
\newcommand{\R}{\numberset{R}}
\newcommand{\C}{\numberset{C}}
\newcommand{\N}{\numberset{N}}

\newcommand{\medint}{-\kern -,40cm\int}
\newcommand{\medintinrigo}{-\kern -,34cm\int}

\newcommand{\contr}{\mathbin{\text{\reflectbox{\scalebox{1.5}{$\lrcorner$}}}}}

\newcommand{\weakly}{\rightharpoonup}
\newcommand{\weakstar}{\stackrel{*}{\weakly}}   

\DeclareMathOperator\supp{supp}

\newcommand{\fr}{\penalty-20\null\hfill\(\blacksquare\)}

\title[Fractional quadratic mass of tempered $k$-currents]{The fractional quadratic mass of \\ tempered  $k$-currents}

\author[M. Cecchini]
{Marco Cecchini}
\address[Marco Cecchini]{Dipartimento di Matematica ``Guido Castelnuovo'', Sapienza Universit\`a di Roma, P.le Aldo Moro 5, I-00185 Roma, Italy}
\email[M. Cecchini]{ma.cecchini@uniroma1.it}

\author[A. Kubin]{Andrea Kubin}
\address[Andrea Kubin]{Institut de Recherche en Math\'ematique et Physique (IRMP),
	Universit\'e catholique de Louvain, Chemin du Cyclotron 2, Box L7.01.05,
	1348 Louvain-la-Neuve, Belgium}
\email{andrea.kubin@uclouvain.be}

\author[M. Ponsiglione]
{Marcello Ponsiglione}
\address[Marcello Ponsiglione]{Dipartimento di Matematica ``Guido Castelnuovo'', Sapienza Universit\`a di Roma, P.le Aldo Moro 5, I-00185 Roma, Italy}
\email[M. Ponsiglione]{ponsigli@mat.uniroma1.it}

\author[E. Spadaro]
{Emanuele Spadaro}
\address[Emanuele Spadaro]{Dipartimento di Matematica ``Guido Castelnuovo'', Sapienza Universit\`a di Roma, P.le Aldo Moro 5, I-00185 Roma, Italy}
\email[E. Spadaro]{emanuele.spadaro@uniroma1.it}

\begin{document}

\begin{abstract}

We introduce a notion of fractional quadratic mass for $k$-dimensional tempered currents in $\mathbb{R}^n$, generalizing the notion of fractional perimeter for $(n-1)$-dimensional boundaries of sets in $\mathbb{R}^n$.
The definition follows De Giorgi's approach via the heat kernel, and we provide characterizations in terms of a Riesz-type energy, a weighted $L^2$ norm of the Fourier transform, and duality with homogeneous fractional Sobolev spaces.

We then establish the first properties of this notion.
For currents carried by smooth $k$-dimensional surfaces, we analyze the asymptotic behavior of the fractional mass as the fractional parameter $s$ tends to $k$ from below and to $k-1$ from above. As $s \to k^-$, the rescaled masses and their first variations localize and converge to those of the area; we then compute the next-order term, which involves the mean curvature. In the limit as  $s \to (k-1)^+$ the fractional mass resembles  flat-type norms. These results extend well-understood phenomena for fractional perimeters and Gagliardo seminorms to this new theory.

Furthermore, we provide a Hodge-type decomposition in this context and explicit solutions to the problem of minimizing the fractional quadratic mass with prescribed boundary. Such a problem has a geometric flavor, resembling fractional Kelvin--Plateau-type problems in higher codimension.

\end{abstract}
	
	\maketitle
	\tableofcontents

\section{Introduction}

In recent years, nonlocal functionals of geometric nature have attracted
increasing attention. The aim of this paper is to introduce and study a nonlocal
energy for $k$-dimensional objects in $\R^n$, in any dimension and
codimension, which is a natural nonlocal counterpart of the $k$-dimensional area.

\subsection*{The notion of fractional quadratic mass}
\text{ }
\medskip

The model for such energies is the $s$-fractional perimeter of a measurable set
$E\subset\R^n$, introduced by Caffarelli, Roquejoffre and Savin
\cite{CRS10} (see also Visintin \cite{V91}):
\begin{equation}\label{eq:frac-perimeter}
	P_s(E)=\int_E\int_{E^c}\frac{1}{|x-y|^{n+s}}\,dx\,dy, \qquad s\in(0,1).
\end{equation}
The energy in \eqref{eq:frac-perimeter} is attributed to the hypersurface $\partial E$,
but it is defined through a volume integral over $E\times E^c$. In other words,
it relies in an essential way on the fact that a hypersurface separates
$\R^n$ into two regions and is the boundary of both. This is also
what makes $P_s$ coincide, up to a constant, with the squared Gagliardo
$H^{s/2}$-seminorm of $\chi_E$.

In codimension higher than one this structure is lost. A closed $k$-dimensional
surface with $k\le n-2$ does not disconnect $\R^n$. It is the boundary of
infinitely many $(k+1)$-dimensional objects, none of which is canonical, so any
energy built on such fillings would depend on an arbitrary choice. A nonlocal
energy for objects of higher codimension must therefore be defined intrinsically,
in terms of the object itself, and this calls for a genuinely new definition.

A guiding example comes from physics, namely the energy of dislocations in
crystals \cite{HirthLotheBook}. In linear elasticity, the stored energy of a
closed dislocation loop $\gamma\subset\R^3$ is a double line integral over
$\gamma\times\gamma$ of a kernel homogeneous of degree $-1$. In its simplest form it reads
\begin{equation}\label{eq:dislocation-energy}
	\int_\gamma\int_\gamma\frac{\tau(x)\cdot\tau(y)}{|x-y|}
	\,d\mathcal{H}^1(x)\,d\mathcal{H}^1(y),
\end{equation}
where $\tau$ is the unit tangent to $\gamma$. This is formally the same as
Neumann's formula for the self-inductance of a current loop \cite{JacksonBook}.
The kernel $|x-y|^{-1}$ is the Newtonian potential in $\R^3$. 
Since $\int_\Sigma\int_\Sigma|x-y|^{-s}\,d\mathcal{H}^k\,d\mathcal{H}^k$ is finite on a
smooth compact $k$-dimensional surface $\Sigma$ if and only if $s<k$, the energy
\eqref{eq:dislocation-energy} is infinite: the self-interaction diverges logarithmically near
the diagonal. A regularization is therefore needed. In the physical literature
one introduces a core radius $\varepsilon$, comparable to the lattice spacing,
and cuts off the interaction at that scale. The energy then behaves like
$|\log\varepsilon|$ times the length of the loop \cite{HirthLotheBook, DGP, CGO}, in close
analogy with the theory of Ginzburg--Landau vortices \cite{BBHBook}. 

A different regularization, natural from the mathematical point of view, keeps
the structure of \eqref{eq:dislocation-energy} but lowers the exponent of the kernel, in the
spirit of dimensional regularization in quantum field theory \cite{tHV72}. For
a compact oriented $k$-dimensional surface $\Sigma$ with unit tangent
$k$-vector $\sigma_\Sigma$ and $s<k$, we consider
\begin{equation}\label{eq:model-energy}
	\int_\Sigma\int_\Sigma\frac{\sigma_\Sigma(x)\cdot\sigma_\Sigma(y)}
	{|x-y|^{s}}\,d\mathcal{H}^k(x)\,d\mathcal{H}^k(y),
\end{equation}
which is finite and, once multiplied by $(k-s)$, converges to
$k\omega_k\mathcal{H}^k(\Sigma)$ ($\omega_k$ denotes the
Lebesgue measure of the unit ball of $\R^k$) as $s\to k^-$ (Theorem~\ref{prop:concentration}),
 in analogy with the
Bourgain--Brezis--Mironescu formula \cite{BBM01}.
The divergence thus appears as a simple pole in $k-s$, as in \cite{tHV72}, and the finite part, which plays the role of a renormalized energy, involves the mean curvature of $\Sigma$ (Theorem~\ref{prop:second-order}).

The \emph{$s$-fractional quadratic mass}
introduced in this paper extends \eqref{eq:model-energy} to arbitrary $k$-dimensional
tempered currents (see Definition~\ref{def:fractional-mass}).
A key feature of this approach is that it is \emph{linear}. The fractional
quadratic mass is a quadratic form, and the space of currents on which it is
finite is a Hilbert space, namely the dual of a homogeneous fractional Sobolev
space (Theorem~\ref{thm:mass-characterization}). 
This sets it apart from the notion of fractional mass proposed by Caselli, Freguglia and Picenni \cite{CFP26,CFP26b}. In their work, the energy of a codimension-two surface is defined as the minimum of the squared $H^{\frac{1+s}{2}}$-seminorm among $\mathbb S^1$-valued maps winding around it. After multiplication by $(1-s)^2$, this energy $\Gamma$-converges as $s\to1^-$, with respect to the flat topology, to a multiple of the $(n-2)$-dimensional area. This construction, in the spirit of Ginzburg--Landau theory, is intrinsically nonlinear because of the target constraint, and has so far been developed only in codimension two.

Our energy, instead, is defined in arbitrary dimensions and codimensions and can be viewed, in some respects, as a linear, real-valued counterpart of the circle-valued formulation in \cite{CFP26, CFP26b} (see Remark~\ref{recompa}), where the $\mathbb S^1$-valued map is replaced by its real-valued lifting.

Our notion of fractional mass contains as special cases the fractional mass of $1$-currents introduced in \cite{CHKOP2025} (which, in turn, extends \eqref{eq:frac-perimeter} from sets in $\mathbb R^2$ to $1$-currents in $\mathbb R^n$) and, in codimension one, the fractional perimeter itself (Proposition~\ref{prop:frac-perimeter}).

\subsection*{Main results and structure of the paper}
\text{ }
\medskip

\noindent\emph{Definition and characterizations.} In Section~\ref{sec:quadratic-mass}
we define the $s$-fractional quadratic mass $\mathrm{M}_s(T)$ of a
$k$-dimensional tempered current $T$ in $\R^n$, for $s\in(0,n)$. Since $T$ is
in general only a distribution, we follow an idea going back to De Giorgi
\cite{DeGiorgi54}, who defined the perimeter of a set by regularizing its
characteristic function with the heat kernel.
We replace $T$ by its heat regularization $W(t)T$, which is represented by a smooth function $F_t$ with polynomial growth (Lemma~\ref{lem:heat-current}), and set $G_{t}^\eps(x) := e^{-4 \varepsilon \pi^2|x|^2} F_{t}(x)$ and
\begin{equation}\label{eq:intro-def-mass}
	\mathrm{M}_s(T):= \liminf_{t \to 0^+} \liminf_{\varepsilon \to 0^+}
	\int_{\R^n} \int_{\R^n} \frac{G^\eps_{t}(x)\cdot
		G^\eps_{t}(y)}{|x-y|^{s}}\, dx\, dy.
\end{equation}
The Gaussian weights in the definition of $G^\eps_t$ cannot be dropped: $F_t$ need not be integrable, whereas the finiteness of $\mathrm{M}_s(T)$ may rely on cancellations between distant parts of $T$; see Example~\ref{ex:regularization}.

$\mathrm{M}_s$ has a simple structure. A tempered
current $T$ has finite $s$-fractional quadratic mass if and only if its Fourier
transform is represented by a function $\widehat T$ with
\begin{equation}\label{eq:intro-fourier-mass}
	\mathrm{M}_s(T)= c(s,n) \int_{\R^n} |\widehat{T}(\xi)|^2\,
	\frac{d\xi}{|\xi|^{n-s}} < +\infty,
\end{equation}
where $c(s,n)$ is the constant defined in \eqref{eq:c-beta-n}
(Lemmas~\ref{lem:mass-fourier} and \ref{lem:mass-fourier-converse}).
Furthermore, another characterization of currents $T$ with finite $s$-fractional quadratic mass is that $T$ belongs to the dual of $\dot H^{\frac{n-s}{2}}$,
with $\mathrm{M}_s(T)$ equal to $c(s,n)$ times the square of the dual norm
(Theorem~\ref{thm:mass-characterization}). In particular, the space $\mathcal{C}^k_s$
of currents with finite $s$-fractional quadratic mass is a Hilbert space. The
Riesz form \eqref{eq:intro-def-mass} is the most convenient for currents carried
by measures, for which it reduces to a double integral of the type
\eqref{eq:model-energy} (Proposition~\ref{lem:measure-mass}), whereas the Fourier
form \eqref{eq:intro-fourier-mass} is the natural one for the linear problems of
Sections~\ref{sec:hodge} and~\ref{sec:kelvin}.

\medskip

\emph{Basic properties of $\mathrm{M}_s$.} In Section~\ref{subsec:mass-properties} we study the
basic properties of $\mathrm{M}_s$. It is lower semicontinuous with respect to
the weak-star convergence of tempered currents
(Lemma~\ref{lem:lsc}). Sequences of currents with equibounded
$s$-fractional quadratic masses and supports in a fixed ball are precompact:
up to subsequences they converge weakly-star, their Fourier transforms converge
locally uniformly, and they converge strongly with respect to $\mathrm{M}_{s'}$
for every $0<s'<s$; if, in addition, their normal masses are equibounded, they
converge in the flat norm (Theorem~\ref{prop:compactness}).

Moreover, a nonzero current with finite $\mathrm{M}_s$ cannot be supported on a compact set with finite $\mathcal{H}^s$ measure
(Proposition~\ref{prop:support-Hs}). In particular, a nonzero
current carried by a $k$-dimensional set with finite $\mathcal{H}^k$ measure has finite $s$-fractional quadratic mass only if $s<k$ (Corollary~\ref{cor:support-Hk}). 

\medskip

\emph{Codimension one case.}
The fractional quadratic mass extends the fractional perimeter. For $n\geq 2$ a bounded measurable set \(E\subset\mathbb R^n\) has finite fractional perimeter, that is, \(P_{\tilde s}(E)<+\infty\), if and only if the boundary of the current \(T_E\) has finite \((n-2+\tilde s)\)-fractional quadratic mass. Moreover, these two quantities coincide up to a multiplicative constant (Proposition~\ref{prop:frac-perimeter}).
Thus the
fractional perimeter, defined in \eqref{eq:frac-perimeter} through a volume integral, is
an energy of the boundary alone. In particular, the
representation of $P_{\tilde s}(E)$ as a double integral over $\partial E\times\partial E$
of $\nu_E(x)\cdot\nu_E(y)\,|x-y|^{-(n-2+\tilde s)}$, known for smooth boundaries, extends,
in the form of Proposition~\ref{prop:frac-perimeter}, to all bounded sets with finite fractional perimeter, including those whose boundary has infinite perimeter in the sense of De Giorgi, such as the fractal sets considered by Visintin \cite{V91}.

In the same spirit, if the boundary of a compactly supported $n$-current has
finite $(n-2+2s')$-fractional quadratic mass for some $s'\in(0,1)$, with $n-2+2s'>0$, then the
current is represented by a function in $H^{s'}_0(U)$, with $U$ an open bounded set containing the support of the current
(Proposition~\ref{prop:perimeter-boundary-mass}). This is a fractional counterpart of the fact that a distribution whose derivative has bounded variation is represented by a function.

\medskip

\emph{Asymptotics and first variation.} In Section~\ref{sec:asymptotics} we
consider currents $T_{\sigma_\Sigma}$  carried by a compact embedded $k$-dimensional surface
$\Sigma\subset\R^n$ oriented with $\sigma_\Sigma$.  Setting 
$\mathrm{M}_s(\Sigma):=\mathrm{M}_s(T_{\sigma_\Sigma})$, 
we study $\mathrm{M}_{k-1+s'}(\Sigma)$ as $s'$ tends to the endpoints of $(0,1)$. This
analysis belongs to a broad line of research on nonlocal energies at the
critical values of the fractional parameter, both for Gagliardo seminorms
\cite{BBM01,MS02,Ponce2004,KPT26, CDKNP23,KLM25,KSS25} and for nonlocal geometric functionals
\cite{ADPM11,DFPV13,CN20,DLNP21,DMPS25,CHKOP2025,CFP26}.
As $s'\to1^-$ (see Theorem~\ref{prop:concentration})
\begin{equation}
	\lim_{s'\to1^-}(1-s')\,\mathrm{M}_{k-1+s'}(\Sigma)
	=k\omega_k  \mathcal{H}^k(\Sigma)
\end{equation}
 and the rescaled first variations of
$\mathrm{M}_{k-1+s'}(\Sigma)$ along a vector field $X\in C^\infty_c(\R^n,\R^n)$
converge to
$k\omega_k\int_\Sigma\div_\Sigma X\,d\mathcal{H}^k$, that is, to a multiple of
the first variation of the area (Proposition~\ref{prop:first-variation}
and Theorem~\ref{prop:first-variation-limit}). 
Then, in Theorem~\ref{prop:second-order}, we compute the next-order term, namely, the finite part mentioned above, which also involves the mean curvature of the set.

As $s'\to0^+$ and $k\geq2$, no rescaling is needed: $\mathrm{M}_{k-1+s'}(\Sigma)$
and the first variations of $\mathrm{M}_{k-1+s'}(\Sigma)$ converge to those of
$\mathrm{M}_{k-1}$ (Theorem~\ref{lem:limit-s-zero}
and~\ref{lem:first-variation-s-zero}), and the next-order term is the Riesz-type
energy with logarithmic kernel (see Theorem~\ref{lem:derivative-s-zero})
\begin{equation}
	-\iint_ {\Sigma\times\Sigma}\frac{\sigma_\Sigma(x)\cdot\sigma_\Sigma(y)}{|x-y|^{k-1}}\,\log|x-y|\,d\mu(x,y),
\end{equation}
in analogy with the $0$-fractional
perimeter of \cite{DLNP21}. In contrast with the case $s'\to1^-$, no curvature
term appears.

\medskip

\emph{Hodge decomposition.} The linear structure of  the space $\mathcal{C}^k_s$  of currents with finite $s$-fractional quadratic mass allows us
to perform a Hodge-type decomposition, which we carry out in
Section~\ref{sec:hodge}. Hodge theory originated on compact Riemannian
manifolds \cite{HodgeBook,deRhamBook,Kodaira1949}, and has since been extended
to $L^p$ and $L^1$ settings \cite{ISS99,Troyanov2009,BB07} and to metric and
nonsmooth spaces \cite{BSSS12,Gigli2018}. Here the ambient space is flat, while
the objects we decompose are weak: for $n\ge 2$ and $k\in\{1,...,n\}$ every $T\in\mathcal{C}^k_s$ can be written as
\begin{equation}
	T=\partial^\star S_T+\partial R_T,
	\qquad \partial S_T=0,\quad \partial^\star R_T=0,
\end{equation}
where $\partial^\star$ is the $\star$-boundary (see
Definition~\ref{def:star-boundary}) and $S_T$, $R_T$ are given
explicitly in Fourier variables (Theorem~\ref{thm:hodge}). The decomposition is
orthogonal, $\mathrm{M}_s(T)=\mathrm{M}_s(\partial^\star S_T)
+\mathrm{M}_s(\partial R_T)$, and contains no harmonic component, since the
Fourier transform of an element of $\mathcal{C}^k_s$ is a function. Moreover,
$(S_T,R_T)$ is the unique pair of minimal energy among all decompositions of
$T$ (Propositions~\ref{prop:char-decomposition} and~\ref{prop:minimality}).
In three dimensions, such a decomposition expresses the fractional mass of a closed curve as a fractional Sobolev energy of its Biot--Savart field, which is the gradient of a scalar potential with unit jump across a spanning surface (see Example~\ref{ecompa}).
\medskip

\emph{A Kelvin-type problem.} Finally, in Section 7, for $n\ge2$, $k\in\{1,\dots,n\}$, $s\in(0,n)$, and a
boundary datum $B\in\mathcal C^{k-1}_{s-2}$ satisfying $\partial B=0$, we minimize $M_s(T)$ among
all tempered $k$-currents $T$ with $\partial T=B$. We prove that the minimizer $T_B$ exists, is
unique and is given explicitly in Fourier variables; moreover, it satisfies $\partial^\star T_B=0$
(Theorem~\ref{thm:kelvin}). Although the
constraint is the same as in the Plateau problem, the minimizer is not a
surface spanning $B$ but a diffuse current. This is the counterpart, in
our setting, of Kelvin's minimum energy principle \cite{Thomson1849, LambBook}: among all incompressible flows with
prescribed boundary flux, the irrotational one has least kinetic energy.

\section{Preliminaries}\label{sec:quadratic-mass_pre}
\subsection{Notation}
We denote by $\mathcal{H}^k$ the
$k$-dimensional Hausdorff measure in $\R^n$, by $B_r(x)$ the open ball of radius
$r$ centered at $x$ (and $B_r:=B_r(0)$), and by $C(\ast,\dots,\ast)$ a positive
constant depending only on $\ast,\dots,\ast$, whose value may change from line
to line. The scalar product of $x,y\in\R^n$ is denoted by $x\cdot y$.

\medskip

\emph{Multivectors and multicovectors.} We denote by $e_1,\dots,e_n$ the
standard basis of $\R^n$ and by $dx^1,\dots,dx^n$ its dual basis. For
$k\in\{0,\dots,n\}$ we let $I_{k,n}$ be the set of multi-indices
$\alpha=(i_1,\dots,i_k)$ with $1\le i_1<\dots<i_k\le n$, and we set
$e_\alpha:=e_{i_1}\wedge\dots\wedge e_{i_k}$ and
$dx^\alpha:=dx^{i_1}\wedge\dots\wedge dx^{i_k}$. These are bases of the space
$\Lambda_k(\R^n)$ of $k$-vectors and of the space $\Lambda^k(\R^n)$ of
$k$-covectors, respectively, and we write $v=\sum_{\alpha}v_\alpha e_\alpha$ and
$\omega=\sum_\alpha\omega^\alpha dx^\alpha$. Vectors and covectors are kept
distinct: we denote by
\[
\langle\omega,v\rangle:=\sum_{\alpha\in I_{k,n}}\omega^\alpha v_\alpha
\]
the duality pairing between $\omega\in\Lambda^k(\R^n)$ and $v\in\Lambda_k(\R^n)$,
and by $v^1\cdot v^2:=\sum_\alpha v^1_\alpha v^2_\alpha$ the scalar product of
$v^1,v^2\in\Lambda_k(\R^n)$ (the scalar product for $\omega^1,\omega^2\in\Lambda^k(\R^n)$ is defined analogously). We denote by $|\cdot|$ the Euclidean norm, both on
$\Lambda_k(\R^n)$ and on $\Lambda^k(\R^n)$, with respect to the above bases, so
that $|\langle\omega,v\rangle|\le|\omega|\,|v|$. A point $\xi\in\R^n$ is identified
with the $1$-vector $\sum_j\xi_je_j$, and we set $\xi^\flat:=\sum_j\xi^j\,dx^j$ with $\xi^j:=\xi_j$.
Given $v\in\Lambda_k(\R^n)$ and $\varphi\in\Lambda^m(\R^n)$ with $m\le k$, the
interior product $v\contr\varphi\in\Lambda_{k-m}(\R^n)$ is defined by
\begin{equation}\label{eq:contr-vectors}
	\langle\psi,v\contr\varphi\rangle=\langle\varphi\wedge\psi,v\rangle
	\qquad\text{for every }\psi\in\Lambda^{k-m}(\R^n),
\end{equation}
see \cite[Section~1.5.1]{FedererBook}. For instance,
$(e_1\wedge e_2)\contr dx^1=e_2$ and $(e_1\wedge e_2)\contr dx^2=-e_1$.

Dealing with Fourier transforms, it is convenient to introduce the spaces
$\Lambda_k(\C^n)$ and $\Lambda^k(\C^n)$  of $k$-vectors and
$k$-covectors with complex coefficients; we extend $\langle\cdot,\cdot\rangle$,
$\cdot$, $\wedge$ and $\contr$ to them by $\C$-bilinearity, we denote by $\bar v$
the vector whose coefficients are the complex conjugates of those of $v$, and we
set $|v|^2:=v\cdot\bar v$. The following identities hold for every $\xi\in\R^n$
and every $w\in\Lambda_k(\C^n)$:
\begin{equation}\label{eq:vector-ids}
	\begin{gathered}
		(w\contr\xi^\flat)\contr\xi^\flat=0,\qquad
		\xi\wedge(w\contr\xi^\flat)+(\xi\wedge w)\contr\xi^\flat=|\xi|^2\,w,\\
		|\xi\wedge w|^2+|w\contr\xi^\flat|^2=|\xi|^2|w|^2.
	\end{gathered}
\end{equation}
They are elementary: choosing an orthonormal basis of $\R^n$ whose first element
is $\xi/|\xi|$, one checks that, for every $\alpha\in I_{k,n}$, either $1\in\alpha$, in which
case $\xi\wedge e_\alpha=0$ and $e_\alpha\contr\xi^\flat=|\xi|\,e_{\alpha\setminus\{1\}}$,
or $1\notin\alpha$, in which case $e_\alpha\contr\xi^\flat=0$ and
$\xi\wedge e_\alpha=|\xi|\,e_1\wedge e_\alpha$; since the maps
$\alpha\mapsto\alpha\setminus\{1\}$ and $\alpha\mapsto\{1\}\cup\alpha$ are injective,
\eqref{eq:vector-ids} follows. In the same way one checks that
\begin{equation}\label{eq:contr-adjoint}
	(\xi\wedge u)\cdot w=u\cdot(w\contr\xi^\flat)
	\qquad\text{for every }\xi\in\R^n,\ u\in\Lambda_{k-1}(\C^n),\ w\in\Lambda_k(\C^n).
\end{equation}

\subsection{Fourier transform and Riesz kernels.} The Fourier transform of
$f\in L^1(\R^n)$ is
\begin{equation}\label{eq:fourier-transform}
	\mathscr{F}[f](\xi):=\int_{\R^n}f(x)\,e^{-2\pi i x\cdot\xi}\,dx,
\end{equation}
and $\mathscr{F}^{-1}[f](x)=\mathscr{F}[f](-x)$. Vector- and covector-valued
functions are transformed componentwise. We recall that, for $a>0$,
\begin{equation}\label{eq:fourier-gaussian}
	\mathscr{F}\big[e^{-a|\cdot|^2}\big](\xi)=\Big(\frac{\pi}{a}\Big)^{\frac n2}
	e^{-\frac{\pi^2}{a}|\xi|^2}.
\end{equation}
For $\beta\in\R$ we set
\begin{equation}\label{eq:riesz-kernel}
	K_\beta(x):=\frac{1}{|x|^{\beta}},\qquad x\in\R^n\setminus\{0\}.
\end{equation}
If $\beta\in(0,n)$, then $K_\beta$ is a tempered distribution and (see
\cite{LandkofBook, SteinBook, DMPS25}) 
\begin{equation}\label{eq:fourier-riesz}
	\mathscr{F}[K_\beta]=c(\beta,n)\,K_{n-\beta},
\end{equation}
where, denoting by $\Gamma$ the Euler gamma function, we have 
\begin{equation}\label{eq:c-beta-n}
	c(\beta,n):=\pi^{\beta-\frac n2}\,\frac{\Gamma\big(\frac{n-\beta}{2}\big)}{\Gamma\big(\frac\beta2\big)}>0 .
\end{equation}
Finally, for $\sigma\in\R$ we denote by $L^2_\sigma$ the space of measurable
functions $f\colon\R^n\to\Lambda_k(\C^n)$ such that
\begin{equation}\label{eq:weighted-norm}
	\|f\|_\sigma^2:=\int_{\R^n}|f(\xi)|^2\,|\xi|^{\sigma-n}\,d\xi<+\infty .
\end{equation}
The degree $k$ will always be clear from the context. By the Cauchy--Schwarz
inequality, for every $f\in L^2_\sigma$ and every measurable
$\varphi\colon\R^n\to\Lambda^k(\C^n)$ we have
\begin{equation}\label{eq:weak-pairing}
	\int_{\R^n}|\langle\varphi,f\rangle|\,d\xi\le\|f\|_\sigma
	\Big(\int_{\R^n}|\varphi(\xi)|^2|\xi|^{n-\sigma}\,d\xi\Big)^{\frac12};
\end{equation}
in particular, if the last integral is finite, then $f\mapsto\int\langle\varphi,f\rangle\,d\xi$ is a continuous linear functional on $L^2_\sigma$.

Let $\mathcal{S}(\R^n)$ denote the space of Schwartz functions on  $\R^n$. We shall repeatedly use the following Parseval-type identity for the Riesz
kernels.
\begin{lemma}\label{lem:riesz-parseval}
	Let $\beta\in(0,n)$ and $\varphi,\psi\in\mathcal{S}(\R^n)$. Then
	\begin{equation}\label{eq:riesz-convolution-parseval}
		\int_{\R^n}\int_{\R^n}\frac{\psi(x)\,\overline{\varphi(y)}}{|x-y|^\beta}\,dx\,dy
		=c(\beta,n)\int_{\R^n}\widehat\psi(\xi)\,\overline{\widehat\varphi(\xi)}\,
		\frac{d\xi}{|\xi|^{n-\beta}} .
	\end{equation}
\end{lemma}
\begin{proof}
	Since $K_\beta$ is locally integrable and bounded outside $B_1$, the double
	integral converges absolutely, and $\bar\varphi*K_\beta$ is a smooth function with
	polynomial growth whose Fourier transform, in the sense of tempered
	distributions, is $\mathscr{F}[\bar\varphi]\,\mathscr{F}[K_\beta]
	=c(\beta,n)\,\overline{\mathscr{F}[\varphi](-\,\cdot)}\,K_{n-\beta}$, by
	\eqref{eq:fourier-riesz}. Testing this identity with $\mathscr{F}^{-1}[\psi]$ and
	using that $K_{n-\beta}$ is even, we obtain \eqref{eq:riesz-convolution-parseval}.
\end{proof}

\subsection{Tempered currents}\label{subsec:tempered-currents}
We denote by $\mathcal{S}^k$ the space of Schwartz $k$-forms, namely of maps
$\omega=\sum_\alpha\omega^\alpha dx^\alpha\colon\R^n\to\Lambda^k(\R^n)$ whose
coefficients $\omega^\alpha$ are real-valued Schwartz functions, endowed with the
Fr\'echet topology induced by the seminorms
\[
\|\omega\|_{M,\beta}:=\sup_{x\in\R^n}(1+|x|)^M|D^\beta\omega(x)|,\qquad M\in\N,\ \beta\in\N^n.
\]
\begin{definition}\label{def:tempered-currents}
	A \emph{$k$-dimensional tempered current} is a continuous linear functional
	$T\colon\mathcal{S}^k\to\R$; we denote by $\mathcal{S}_k$ the space of such
	currents. The boundary of $T\in\mathcal{S}_k$ is the current
	$\pa T\in\mathcal{S}_{k-1}$ defined by $\pa T(\omega):=T(d\omega)$ for
	$\omega\in\mathcal{S}^{k-1}$, where $d$ is the exterior derivative. The support
	$\supp(T)$ is the complement of the largest open set $W$ such that $T(\omega)=0$
	for every $\omega\in\mathcal{S}^k$ with $\supp(\omega)\subset W$.
\end{definition}
We say that $T\in\mathcal{S}_k$ is \emph{represented} by a
measurable function $f\colon\R^n\to\Lambda_k(\R^n)$ if
$T(\omega)=\int_{\R^n}\langle\omega,f\rangle\,dx$ for every $\omega\in\mathcal{S}^k$
(the integral being absolutely convergent). We sometimes write $T_x(\omega(x))$ instead of $T(\omega)$ to emphasize the
integration variable. 

We denote by $\mathcal{S}^k_\C:=\mathcal{S}^k+i\,\mathcal{S}^k$ the space of
Schwartz $k$-forms with values in $\Lambda^k(\C^n)$. Every $T\in\mathcal{S}_k$
extends uniquely to a $\C$-linear functional on $\mathcal{S}^k_\C$, still denoted
by $T$, by setting $T(\omega_1+i\omega_2):=T(\omega_1)+iT(\omega_2)$; note that
$T(\bar\omega)=\overline{T(\omega)}$.

Given a real-valued $\varphi\in\mathcal{S}(\R^n)$ and $\omega\in\mathcal{S}^k$, the
convolution $\varphi*\omega$ (computed componentwise) belongs to
$\mathcal{S}^k$, and for $T\in\mathcal{S}_k$ we define $T*\varphi\in\mathcal{S}_k$
by $T*\varphi(\omega):=T(\varphi*\omega)$.
\begin{lemma}\label{lem:convolution-function}
	Let $T\in\mathcal{S}_k$ and $\varphi\in\mathcal{S}(\R^n)$, $\varphi$ real-valued. Then $T*\varphi$ is
	represented by the function $f\in C^\infty(\R^n,\Lambda_k(\R^n))$ given by
	\begin{equation}\label{eq:convolution-function}
		f(x)=\sum_{\alpha\in I_{k,n}}T_z\big(\varphi(z-x)\,dz^\alpha\big)\,e_\alpha .
	\end{equation}
	Moreover, for every $\beta\in\N^n$ there exist $C>0$ and $M\in\N$ such that
	\begin{equation}\label{eq:polynomial-growth}
		|D^\beta f(x)|\le C(1+|x|)^M\qquad\text{for every }x\in\R^n.
	\end{equation}
\end{lemma}
\begin{proof}
	By the continuity of $T$, there exist $C>0$ and finitely many seminorms
	$\|\cdot\|_{M_i,\beta_i}$, $i=1,\dots,l$, such that
	$|T(\omega)|\le C\sum_{i}\|\omega\|_{M_i,\beta_i}$ for every $\omega\in\mathcal{S}^k$.
	Since $1+|z|\le(1+|z-x|)(1+|x|)$, we get
	$\|\varphi(\cdot-x)\,dz^\alpha\|_{M_i,\beta_i}\le(1+|x|)^{M_i}\|\varphi\|_{M_i,\beta_i}$,
	which gives \eqref{eq:polynomial-growth} for $\beta=0$. The map
	$x\mapsto\varphi(\cdot-x)\in\mathcal{S}(\R^n)$ is smooth, with
	$D^\beta_x\big(\varphi(\cdot-x)\big)=(-1)^{|\beta|}(D^\beta\varphi)(\cdot-x)$; hence
	$f\in C^\infty(\R^n,\Lambda_k(\R^n))$, and \eqref{eq:polynomial-growth} follows
	from the previous estimate applied to $D^\beta\varphi$. Finally, let
	$\omega\in\mathcal{S}^k$. The Riemann sums of the integral
	$\varphi*\omega(z)=\int_{\R^n}\varphi(z-x)\omega(x)\,dx$ converge to
	$\varphi*\omega$ in $\mathcal{S}^k$; applying $T$ to them and passing to the limit,
	using the continuity of $T$ and the polynomial growth of $f$, we obtain
	$T(\varphi*\omega)=\int_{\R^n}\langle\omega(x),f(x)\rangle\,dx$.
\end{proof}
Throughout the paper we fix a radial function $\rho\in C^\infty_c(B_1,[0,+\infty))$
with $\int_{\R^n}\rho\,dx=1$, and we set $\rho_\delta(x):=\delta^{-n}\rho(x/\delta)$
for $\delta\in(0,1)$.


By Lemma~\ref{lem:convolution-function}, $T_\delta:=T*\rho_\delta$ is represented by a smooth
function $t_\delta$, that is,
\begin{equation}\label{eq:mollified-current-function}
	T_\delta(\omega)= T*\rho_\delta(\omega) = \int_{\R^n}\langle\omega,t_\delta\rangle\,dx,\qquad
	t_\delta(x)=\sum_{\alpha\in I_{k,n}}T_z\big(\rho_\delta(z-x)\,dz^\alpha\big)\,e_\alpha ;
\end{equation}
moreover, $T_\delta\weakstar T$ in $\mathcal{S}_k$ as $\delta\to0^+$, and
$t_\delta\in C^\infty_c(\R^n,\Lambda_k(\R^n))$ if $T$ has compact support.

\subsection{Homogeneous Sobolev seminorms.} For $\sigma>0$ and $\omega\in\mathcal{S}^k_\C$
(in particular for  $\omega\in\mathcal{S}^k)$ we set
\begin{equation}\label{eq:homogeneous-seminorm}
	[\omega]_{\dot H^\sigma}^2:=\int_{\R^n}|\xi|^{2\sigma}\,|\mathscr{F}[\omega](\xi)|^2\,d\xi ,
\end{equation}
and, for $T\in\mathcal{S}_k$,
\begin{equation}\label{eq:dual-norm}
	\|T\|_{\dot H^{-\sigma}}:=\sup\big\{T(\omega):\ \omega\in\mathcal{S}^k,\ [\omega]_{\dot H^\sigma}\le1\big\}\in[0,+\infty] .
\end{equation}
We say that $T$ belongs to the dual of $\dot H^\sigma$ if
$\|T\|_{\dot H^{-\sigma}}<+\infty$. \\

If $\|T\|_{\dot H^{-\sigma}}<+\infty$, then
\[
|T(\omega)|\le\|T\|_{\dot H^{-\sigma}}[\omega]_{\dot H^\sigma}
\qquad\text{for every }\omega\in\mathcal S^k .
\]

The inequality also holds for every \(\omega\in\mathcal{S}^k_{\mathbb C}\). Indeed, writing \(\omega=u+iv\), with \(u,v\in\mathcal{S}^k\), we have
$
[\omega]^2_{\dot H^\sigma}
=[u]^2_{\dot H^\sigma}+[v]^2_{\dot H^\sigma},
$
since, for real-valued \(u,v\in\mathcal{S}^k\), the integral
\[
\int_{\mathbb R^n}|\xi|^{2\sigma}
\mathscr F[u]\cdot\overline{\mathscr F[v]}\,d\xi
\]
is real. Moreover, choosing \(\theta\in\mathbb R\) such that \(e^{-i\theta}T(\omega)\) is real and nonnegative, we obtain
\[
|T(\omega)|
=T\big(\operatorname{Re}(e^{-i\theta}\omega)\big),
\]
where we have used that \(T\) is real-valued on real forms. The inequality for real forms, together with
$
[\operatorname{Re}(e^{-i\theta}\omega)]_{\dot H^\sigma}
\leq [\omega]_{\dot H^\sigma}$,
then yields the desired estimate.


For $s'\in(0,1)$ and
$u\in\mathcal{S}(\R^n)$ we recall that (see \cite[Proposition~3.4]{DiNPV2012} and
\cite[Proposition~5.6]{Garofalo2017})
\begin{gather}\label{eq:gagliardo-fourier}
[u]^2_{H^{s'}}:=\int_{\R^n}\int_{\R^n}\frac{|u(x)-u(y)|^2}{|x-y|^{n+2s'}}\,dx\,dy
	=\tilde c(s',n)\,[u]^2_{\dot H^{s'}},\\
	\tilde c(s',n) :=\frac{2\,\pi^{2s'+\frac n2}\,\Gamma(1-s')}{s'\,\Gamma\big(\frac{n+2s'}{2}\big)} ,
\end{gather}
and that the identity extends to every $u\in L^2(\R^n)$, both sides being possibly
infinite.

\subsection{Fourier transform of tempered currents}\label{subsec:fourier}
For $\omega\in\mathcal{S}^k_\C$ we set
$$
\mathscr{F}[\omega]:=\sum_\alpha\mathscr{F}[\omega^\alpha]\,dx^\alpha\in\mathcal{S}^k_\C.
$$
The Fourier transform of $T\in\mathcal{S}_k$ is the $\C$-linear functional
\begin{equation}\label{eq:fourier-current}
	\mathscr{F}[T]\colon\mathcal{S}^k_\C\to\C,\qquad\mathscr{F}[T](\omega):=T(\mathscr{F}[\omega]),
\end{equation}
so that, by the Fourier inversion theorem,
$T(\omega)=\mathscr{F}[T](\mathscr{F}^{-1}[\omega])$ for every $\omega\in\mathcal{S}^k_\C$.
We say that $\mathscr{F}[T]$ is represented by a measurable function
$\widehat T\colon\R^n\to\Lambda_k(\C^n)$ if
\[
\mathscr{F}[T](\omega)=\int_{\R^n}\langle\omega,\widehat T\rangle\,d\xi
\qquad\text{for every }\omega\in\mathcal{S}^k_\C ,
\]
the integral being absolutely convergent. Such a function is unique up to null
sets. Since $T$ is real, it satisfies
\begin{equation}\label{eq:fourier-real}
	\widehat T(-\xi)=\overline{\widehat T(\xi)}\qquad\text{for a.e. }\xi\in\R^n.
\end{equation}

If $T$ is represented by a function $f$ with
$f\in L^1(\R^n,\Lambda_k(\R^n))$, then $\mathscr{F}[T]$ is represented by
$\mathscr{F}[f]$, because $\int\mathscr{F}[a]\,b\,dx=\int a\,\mathscr{F}[b]\,d\xi$.
More generally, if $\mathscr{F}[T]$ is represented by $\widehat T$ and
$\varphi\in\mathcal{S}(\R^n)$ is real-valued and even, then
$\varphi*\mathscr{F}[\omega]=\mathscr{F}\big[\widehat\varphi\,\omega\big]$ gives

\begin{equation}\label{eq:fourier-convolution}
	\widehat{T*\varphi}=\mathscr{F}[\varphi]\,\widehat T .
\end{equation}

A smooth function $f\colon\mathbb R^n\to\mathbb C^m$ is said to have moderate growth if, for every $\beta\in\mathbb N^n$, there exist $C>0$ and $M\in\mathbb N$ such that
$$
|D^\beta f(\xi)|\le C(1+|\xi|)^M
\qquad\text{for every }\xi\in\mathbb R^n.
$$
We extend this terminology to smooth differential forms and currents.

The following version of the Paley--Wiener theorem is proved as for
distributions; see \cite[Proposition~8.51]{FollandBook} and
\cite[Theorem~7.3.1]{HormanderBook}.

\begin{theorem}\label{thm:paley-wiener}
	Let $T\in\mathcal{S}_k$ have compact support, and let $\varphi\in C^\infty_c(\R^n)$
	be such that $\varphi=1$ in a neighbourhood of $\supp(T)$. Then $\mathscr{F}[T]$ is
	represented by the smooth function with moderate growth
	\[
	\widehat T(\xi)=\sum_{\alpha\in I_{k,n}}T_z\big(\varphi(z)\,e^{-2\pi i\xi\cdot z}\,dz^\alpha\big)\,e_\alpha ,
	\]
	which does not depend on $\varphi$. 
\end{theorem}

The following is a basic identity for the Fourier transform of the boundary of a current.

\begin{lemma}\label{lem:fourier-boundary}
Let $T\in\mathcal{S}_k$ be such that $\mathscr{F}[T]$ is represented by a function
$\widehat T$. Then $\mathscr{F}[\pa T]$ is represented by the function
\begin{equation}\label{eq:fourier-symbols-functions}
	\widehat{\pa T}(\xi)=-2\pi i\,\widehat T(\xi)\contr\xi^\flat .
\end{equation}
\end{lemma}
\begin{proof}
Let $\omega\in\mathcal{S}^{k-1}_\C$. Since
$\pa_{\xi_j}\mathscr{F}[f]=\mathscr{F}[-2\pi i\,x_jf(x)]$, we have
$d\,\mathscr{F}[\omega]=\mathscr{F}[-2\pi i\,x^\flat\wedge\omega(x)]$. Hence, by
\eqref{eq:contr-vectors},
\[
\mathscr{F}[\pa T](\omega)=T\big(d\,\mathscr{F}[\omega]\big)
=-2\pi i\int_{\R^n}\langle\xi^\flat\wedge\omega(\xi),\widehat T(\xi)\rangle\,d\xi
=-2\pi i\int_{\R^n}\langle\omega(\xi),\widehat T(\xi)\contr\xi^\flat\rangle\,d\xi .\qedhere
\]
\end{proof}

We denote by $\gamma_t(x):=(4\pi t)^{-\frac n2}e^{-\frac{|x|^2}{4t}}$, $t>0$, the
heat kernel, and, for $T\in\mathcal{S}_k$, by $W(t)T:=T*\gamma_t$ its heat
regularization.
By \eqref{eq:fourier-gaussian},
$\mathscr{F}[\gamma_t](\xi)=e^{-4\pi^2t|\xi|^2}$.
The following is well known.

\begin{lemma}\label{lem:heat-current}
Let $T\in\mathcal{S}_k$. Then:
\begin{itemize}
	\item[1)] $W(t)T\weakstar T$ in $\mathcal{S}_k$ as $t\to0^+$, and
	$W(t_1+t_2)T=W(t_1)W(t_2)T$ for every $t_1,t_2>0$;
	\item[2)] for every $t>0$, $W(t)T$ is represented by the smooth function with moderate growth
	\begin{equation}\label{eq:heat-current-function}
		F_t(x):=\sum_{\alpha\in I_{k,n}}T_z\big(\gamma_t(z-x)\,dz^\alpha\big)\,e_\alpha.
	\end{equation}
	\item[3)] if $\mathscr{F}[T]$ is represented by a function $\widehat T$,
	then $\mathscr{F}[W(t)T]$ is represented by the function
	$e^{-4\pi^2t|\xi|^2}\,\widehat T(\xi)$.
\end{itemize}
\end{lemma}

\begin{proof}
Statement 1) follows from $\gamma_t*\omega\to\omega$ in $\mathcal{S}^k$ as $t\to0^+$
and from $\gamma_{t_1}*\gamma_{t_2}=\gamma_{t_1+t_2}$; statement 2) follows from
Lemma~\ref{lem:convolution-function}, and statement 3) from
\eqref{eq:fourier-convolution}.
\end{proof}

\section{The $s$-fractional quadratic mass of tempered currents}\label{sec:quadratic-mass}

\subsection{Definition and Fourier characterization}

As explained in the introduction, we define the fractional quadratic mass of a tempered $k$-current following the approach by De Giorgi via the regularization by the heat semigroup.

\begin{definition}\label{def:fractional-mass}
Let $T\in\mathcal{S}_k$ and $s\in(0,n)$. The \emph{$s$-fractional quadratic mass}
of $T$ is
\begin{equation}\label{eq:def-fractional-mass}
	\mathrm{M}_s(T):=\liminf_{t\to0^+}\liminf_{\eps\to0^+}\int_{\R^n}\int_{\R^n}
	\frac{e^{-4\eps\pi^2|x|^2}F_t(x)\cdot e^{-4\eps\pi^2|y|^2}F_t(y)}{|x-y|^s}\,dx\,dy ,
\end{equation}
where $F_t$ is given by \eqref{eq:heat-current-function}. 
We denote by
$\mathcal{C}^k_s$ the space of currents $T\in\mathcal{S}_k$ with
$\mathrm{M}_s(T)<+\infty$.
\end{definition}

\begin{remark}
\rm
The $\eps$-regularization is necessary in order to make sense of the formula \eqref{eq:def-fractional-mass}, for the fractional mass can be finite even though for arbitrarily small $t>0$  the function
$(x,y)\mapsto F_t(x)\cdot F_t(y)\,|x-y|^{-s}$ is not absolutely integrable on
$\R^n\times\R^n$; see Appendix \ref{sec:example}.
\end{remark}

The set of currents with finite fractional quadratic mass can also be characterized via Fourier.

\begin{lemma}\label{lem:mass-fourier}
Let $s\in(0,n)$ and $T\in\mathcal{C}^k_s$. Then $\mathscr{F}[T]$ is represented by
a function $\widehat T\in L^2_s$, and $c(s,n)\|\widehat T\|^2_s\le\mathrm{M}_s(T)$.
\end{lemma}
\begin{proof}
For $t,\eps>0$ we set $G_{t,\eps}(x):=e^{-4\eps\pi^2|x|^2}F_t(x)$ and
$g_{t,\eps}:=\mathscr{F}[G_{t,\eps}]$. By Lemma~\ref{lem:heat-current},
$G_{t,\eps}\in\mathcal{S}(\R^n,\Lambda_k(\R^n))$, so that, applying
Lemma~\ref{lem:riesz-parseval} to each component,
\begin{equation}\label{eq:mass-fourier-proof-1}
	\int_{\R^n}\int_{\R^n}\frac{G_{t,\eps}(x)\cdot G_{t,\eps}(y)}{|x-y|^s}\,dx\,dy
	=c(s,n)\,\|g_{t,\eps}\|_s^2 .
\end{equation}
Since $\mathrm{M}_s(T)<+\infty$, there exist $t_j\to0^+$ and, for every $j$,
$\eps_{j,i}\to0^+$ as $i\to+\infty$ such that the right-hand side of
\eqref{eq:mass-fourier-proof-1} with $t=t_j$, $\eps=\eps_{j,i}$ converges, first as
$i\to+\infty$ and then as $j\to+\infty$, to $\mathrm{M}_s(T)$. By weak compactness,
up to subsequences,
\begin{equation}\label{eq:mass-fourier-weak-limits}
	g_{t_j,\eps_{j,i}}\weakly g_j\ \text{ as }i\to+\infty\quad\text{and}\quad
	g_j\weakly g\ \text{ as }j\to+\infty\qquad\text{weakly in }L^2_s,
\end{equation}
and $c(s,n)\|g\|_s^2\le\mathrm{M}_s(T)$ by the weak lower semicontinuity of the norm. Let
now $\varphi\in\mathcal{S}^k_\C$. By Lemma~\ref{lem:heat-current}, the dominated
convergence theorem and the identity $\int\mathscr{F}[a]\,b\,dx=\int a\,\mathscr{F}[b]\,d\xi$,
\[
\begin{split}
\mathscr{F}[T](\varphi)&=\lim_{j}W(t_j)T(\mathscr{F}[\varphi])
=\lim_j\lim_i\int_{\R^n}e^{-4\eps_{j,i}\pi^2|x|^2}\langle\mathscr{F}[\varphi],F_{t_j}\rangle\,dx\\
&=\lim_j\lim_i\int_{\R^n}\langle\varphi,g_{t_j,\eps_{j,i}}\rangle\,d\xi
=\int_{\R^n}\langle\varphi,g\rangle\,d\xi ,
\end{split}
\]
where the last equality follows from \eqref{eq:mass-fourier-weak-limits} and
\eqref{eq:weak-pairing}, since $\int|\varphi|^2|\xi|^{n-s}\,d\xi<+\infty$. Hence
$\mathscr{F}[T]$ is represented by $g$.
\end{proof}

\begin{lemma}\label{lem:mass-fourier-converse}
Let $s\in(0,n)$ and let $T\in\mathcal{S}_k$ be such that $\mathscr{F}[T]$ is
represented by a function $\widehat T\in L^2_s$. Then $T\in\mathcal{C}^k_s$ and
$\mathrm{M}_s(T)=c(s,n)\|\widehat T\|_s^2$ with $c(s,n)$ defined in  \eqref{eq:c-beta-n}; moreover, the $\liminf$'s in
\eqref{eq:def-fractional-mass} are limits.
\end{lemma}
\begin{proof}
Fix $t>0$ and set $G_t(\xi):=e^{-4\pi^2t|\xi|^2}\widehat T(\xi)$. By the
Cauchy--Schwarz inequality,
$$
\int|G_t|\,d\xi\le\|\widehat T\|_s\big(\int e^{-8\pi^2t|\xi|^2}|\xi|^{n-s}d\xi\big)^{1/2}<+\infty,
$$
so that
$\mathscr{F}[F_t] = G_t$ is integrable, $F_t$ is bounded and continuous,  $e^{-4\eps\pi^2|\cdot|^2}F_t$ is integrable; since $\mathscr{F}[e^{-4\eps\pi^2|\cdot|^2}]=\gamma_\eps$ by
\eqref{eq:fourier-gaussian}, we get $\mathscr{F}[e^{-4\eps\pi^2|\cdot|^2}F_t]=G_t*\gamma_\eps$,
and, by \eqref{eq:mass-fourier-proof-1},
\begin{equation}\label{eq:mass-fourier-proof-2}
	\int_{\R^n}\int_{\R^n}\frac{e^{-4\eps\pi^2|x|^2}F_t(x)\cdot e^{-4\eps\pi^2|y|^2}F_t(y)}{|x-y|^s}\,dx\,dy
	=c(s,n)\int_{\R^n}|G_t*\gamma_\eps|^2\,|\xi|^{s-n}\,d\xi .
\end{equation}
Let $\mathcal{M}f(\xi):=\sup_{r>0}\frac{1}{\mathcal{H}^n(B_r)}\int_{B_r(\xi)}|f|\,d\eta$
be the Hardy--Littlewood maximal function. Since $\gamma_\eps$ is radial,
nonincreasing in $|\xi|$ and has unit integral, we have
$|G_t*\gamma_\eps|\le\mathcal{M}G_t$ (see \cite[Chapter~III, Theorem~2]{SteinBook}).
Moreover, the weight $|\xi|^{s-n}$ satisfies Muckenhoupt's $A_2$ condition, since
$0<n-s<n$
hence, by \cite[Theorem~9]{Muckenhoupt1972},
\[
\int_{\R^n}(\mathcal{M}G_t)^2\,|\xi|^{s-n}\,d\xi\le C(n,s)\int_{\R^n}|G_t|^2|\xi|^{s-n}\,d\xi
\le C(n,s)\|\widehat T\|_s^2 .
\]
Since $G_t*\gamma_\eps\to G_t$ a.e.\ as $\eps\to0^+$, the dominated convergence
theorem shows that the right-hand side of \eqref{eq:mass-fourier-proof-2}
converges, as $\eps \to 0$, to $c(s,n)\int e^{-8\pi^2t|\xi|^2}|\widehat T|^2|\xi|^{s-n}\,d\xi$, which in
turn converges  to $c(s,n)\|\widehat T\|_s^2$ as $t\to0^+$ by monotone convergence.
\end{proof}

A consequence is the full characterization of currents with finite fractional quadratic mass in terms of Fourier and dual of fractional Sobolev spaces.

\begin{theorem}\label{thm:mass-characterization}
Let $s\in(0,n)$ and $T\in\mathcal{S}_k$. The following are equivalent:
\begin{itemize}
	\item[(i)] $T\in\mathcal{C}^k_s$;
	\item[(ii)] $\mathscr{F}[T]$ is represented by a function $\widehat T\in L^2_s$;
	\item[(iii)] $T$ belongs to the dual of $\dot H^{\frac{n-s}{2}}$.
\end{itemize}
Moreover, recalling the definition of  $c(s,n)$  in  \eqref{eq:c-beta-n},
\begin{equation}\label{eq:mass-characterization}
	\mathrm{M}_s(T)=c(s,n)\,\|\widehat T\|^2_s=c(s,n)\,\|T\|^2_{\dot H^{-\frac{n-s}{2}}} .
\end{equation}
\end{theorem}

\begin{proof}
The equivalence of (i) and (ii), together with the first equality in
\eqref{eq:mass-characterization}, follows from Lemmas~\ref{lem:mass-fourier}
and~\ref{lem:mass-fourier-converse}. Set $\sigma:=\frac{n-s}{2}$.

(ii)$\Rightarrow$(iii). Let $\omega\in\mathcal{S}^k$. Since
$|\mathscr{F}^{-1}[\omega](\xi)|=|\mathscr{F}[\omega](-\xi)|$, by
\eqref{eq:weak-pairing} we have
\begin{equation}\label{insieme}
|T(\omega)|=\Big|\int_{\R^n}\langle\mathscr{F}^{-1}[\omega],\widehat T\rangle\,d\xi\Big|
\le\|\widehat T\|_s\,[\omega]_{\dot H^\sigma} \implies \|T\|_{\dot H^{-\sigma}}\leq \|\widehat T\|_s.
\end{equation}

(iii)$\Rightarrow$(ii). Let $H$ be the complex Hilbert space of measurable maps
$\varphi\colon\R^n\to\Lambda^k(\C^n)$ with
$\|\varphi\|_H^2:=\int|\varphi|^2|\xi|^{n-s}\,d\xi<+\infty$, in which $\mathcal{S}^k_\C$
is dense. Since $\mathscr{F}[\mathscr{F}[\varphi]](\xi)=\varphi(-\xi)$, we have
$[\mathscr{F}[\varphi]]_{\dot H^\sigma}=\|\varphi\|_H$, and therefore

$$
|\mathscr{F}[T](\varphi)|=|T(\mathscr{F}[\varphi])|
\leq\|T\|_{\dot H^{-\sigma}}[\mathscr{F}[\varphi]]_{\dot H^\sigma}
=\|T\|_{\dot H^{-\sigma}}\|\varphi\|_H
$$
for every $\varphi\in\mathcal{S}^k_{\mathbb C}$.
By density and by the Riesz representation theorem,
there exists $h\in H$ with $\|h\|_H\le\|T\|_{\dot H^{-\sigma}}$ such that
$\mathscr{F}[T](\varphi)=\sum_\alpha\int\varphi_\alpha\overline{h_\alpha}\,|\xi|^{n-s}\,d\xi$.
Hence $\mathscr{F}[T]$ is represented by
$\widehat T:=|\xi|^{n-s}\sum_\alpha\overline{h_\alpha}\,e_\alpha$, and
$\|\widehat T\|_s=\|h\|_H\le\|T\|_{\dot H^{-\sigma}}$. 
Combining this estimate with \eqref{insieme}
we conclude that
$
\|\widehat T\|_s=\|T\|_{\dot H^{-\sigma}},
$
which proves the second equality in \eqref{eq:mass-characterization}.
\end{proof}

\begin{corollary}
	$\mathcal{C}^k_s$ is a real Hilbert space with respect to the scalar product
	\begin{equation}\label{eq:mass-scalar-product}
		(T,S)_s:=c(s,n)\int_{\R^n}\widehat T(\xi)\cdot\overline{\widehat S(\xi)}\,|\xi|^{s-n}\,d\xi ,
		\qquad (T,T)_s=\mathrm{M}_s(T).
	\end{equation}
\end{corollary}

\begin{proof}
By \eqref{eq:fourier-real}, the integrand in \eqref{eq:mass-scalar-product}
takes conjugate values at $\xi$ and $-\xi$, so that $(T,S)_s$ is real, and
$(\cdot,\cdot)_s$ is a scalar product on $\mathcal{C}^k_s$ by
\eqref{eq:mass-characterization}. The map $T\mapsto\widehat T$ is, up to the factor
$c(s,n)^{1/2}$, an isometry from $\mathcal{C}^k_s$ onto the closed subspace of
$L^2_s$ of the functions satisfying \eqref{eq:fourier-real}: 
Indeed, for every $f\in L^2_s$ satisfying \eqref{eq:fourier-real},
the current
\begin{equation}\label{eq:current-from-L2}
	T(\omega):=\int_{\R^n}\langle\mathscr{F}^{-1}[\omega],f\rangle\,d\xi,\qquad\omega\in\mathcal{S}^k,
\end{equation}
is real valued by \eqref{eq:fourier-real}, it is continuous by
\eqref{eq:weak-pairing}, and $\mathscr{F}[T]$ is represented by $f$. Hence
$\mathcal{C}^k_s$ is complete.
\end{proof}

\subsection{Connection with the fractional perimeter}
Here  we show that for currents that are the boundary of the current associated with
a  measurable set, the notion of  fractional perimeter and that of  fractional quadratic mass coincide.

%
%

For a bounded measurable set $E\subset\R^n$ we denote by $T_E$ the current represented by $\chi_E\,e_1\wedge\dots\wedge e_n$.
Moreover, recalling \eqref{eq:c-beta-n} and \eqref{eq:gagliardo-fourier},
set 
$$
\alpha := \frac{\tilde c(\tilde s/2,n)}{8\pi^2\,c(n-2+\tilde s,n)} \, .
$$

\begin{proposition}\label{prop:frac-perimeter}
Let $\tilde s\in(0,1), n\geq 2$ and let $E\subset\R^n$ be a bounded measurable set. Then,
\[
P_{\tilde s}(E)= \alpha\,\mathrm{M}_{n-2+\tilde s}(\pa T_E).
\]
\end{proposition}

\begin{proof}

Since $P_{\tilde s}(E)=\frac12[\chi_E]^2_{H^{\tilde s/2}}$, by \eqref{eq:gagliardo-fourier}
we have
\begin{align*}
P_{\tilde s}(E)&=\frac12\tilde c(\tilde s/2,n)\int|\xi|^{\tilde s} ||\mathscr{F}[\chi_E](\xi)|^2\,d\xi\\
&= \alpha\, 4\pi^2c(n-2+\tilde s,n)\int_{\R^n}|\xi|^{\tilde s}|\mathscr{F}[\chi_E](\xi)|^2\,d\xi\\
&= \alpha \mathrm{M}_{n-2+\tilde s}(\pa T_E),
\end{align*}
where in the last equality we used Theorem~\ref{thm:mass-characterization} and
the identity
\[
|\widehat{\pa T_E}(\xi)|^2=4\pi^2|\xi|^2|\mathscr{F}[\chi_E](\xi)|^2,
\]
which follows from $\widehat{T_E}=\mathscr{F}[\chi_E]\,e_1\wedge\dots\wedge e_n$,
Lemma~\ref{lem:fourier-boundary} and \eqref{eq:vector-ids}.
\end{proof}

\subsection{Fractional masses of compactly supported distributions and measures}\label{subsec:measures}
We recall some known facts.

\begin{itemize}
	\item[(a)] If $\mu$ is a positive Radon measure with compact support in
	$\R^n$ and $s\in(0,n)$, then (see \cite[Lemma~12.12]{MattilaBook})
	\begin{equation}\label{eq:energy-measure}
		\int_{\R^n}\int_{\R^n}\frac{d\mu(x)\,d\mu(y)}{|x-y|^s}
		=c(s,n)\int_{\R^n}|\mathscr{F}[\mu](\xi)|^2\,|\xi|^{s-n}\,d\xi .
	\end{equation}
	
	\item[(b)] Let $\mu$ be a $\Lambda_k(\R^n)$-valued Radon measure with finite total variation $|\mu|$ and polar density $g:=\frac{d\mu}{d|\mu|}$. The current
	\[
	T_\mu(\omega):=\int_{\R^n}\langle\omega,g\rangle\,d|\mu|,\qquad\omega\in\mathcal{S}^k,
	\]
	belongs to $\mathcal{S}_k$ (because $|T_\mu(\omega)|\le|\mu|(\R^n)\sup|\omega|$) and $\mathscr{F}[T_\mu]$ is represented by the bounded continuous function $\mathscr{F}[\mu]$.
\end{itemize}

\begin{lemma}\label{lem:mollification}
	Let $s\in(0,n)$ and let $T\in\mathcal{C}^k_s$ have compact support. Then
	\begin{equation}\label{eq:mollification-mass}
		\mathrm{M}_s(T_\delta)=\int_{\R^n}\int_{\R^n}\frac{t_\delta(x)\cdot t_\delta(y)}{|x-y|^s}\,dx\,dy
		\qquad\text{and}\qquad
		\lim_{\delta\to0^+}\mathrm{M}_s(T_\delta)=\mathrm{M}_s(T),
	\end{equation}
	where $T_\delta$ and $t_\delta$ are defined in \eqref{eq:mollified-current-function}. 
\end{lemma}
\begin{proof}
	Since $\rho$ is radial, $\mathscr{F}[\rho_\delta](\xi)=\mathscr{F}[\rho](\delta\xi)$ is
	real and even, $|\mathscr{F}[\rho]|\le1$ and $\mathscr{F}[\rho](0)=1$. By
	\eqref{eq:fourier-convolution},
	\begin{equation}\label{eq:mollification-proof-3}
		\mathscr{F}[t_\delta](\xi)=\widehat{T_\delta}(\xi)=\mathscr{F}[\rho](\delta\xi)\,\widehat T(\xi).
	\end{equation}
	Since $t_\delta\in C^\infty_c(\R^n,\Lambda_k(\R^n))$, the first identity in
	\eqref{eq:mollification-mass} follows from \eqref{eq:mass-characterization} and
	Lemma~\ref{lem:riesz-parseval}, applied to each component of $t_\delta$. The second
	one follows from \eqref{eq:mass-characterization}, \eqref{eq:mollification-proof-3}
	and the dominated convergence theorem.
\end{proof}

\begin{proposition}\label{lem:measure-mass}
	Let $\mu$ be a $\Lambda_k(\R^n)$-valued Radon measure on $\R^n$ with finite total
	variation, let $g:=\frac{d\mu}{d|\mu|}$ and $s\in(0,n)$, and assume that
	$|x-y|^{-s}\in L^1_{|\mu|\otimes|\mu|}(\R^n\times\R^n)$. Then $T_\mu\in\mathcal{C}^k_s$ and
	\[
	\mathrm{M}_s(T_\mu)=\int_{\R^n}\int_{\R^n}\frac{g(x)\cdot g(y)}{|x-y|^s}\,d|\mu|(x)\,d|\mu|(y).
	\]
\end{proposition}
\begin{proof}
	By the definition of the Gamma function and \eqref{eq:fourier-gaussian} we have
	\begin{align*}
	& |x-y|^{-s}=\Gamma(\frac s2)^{-1}\int_0^{+\infty}\eta^{\frac s2-1}e^{-\eta|x-y|^2}\,d\eta, \\
	& e^{-\eta|x-y|^2}=(\frac\pi\eta)^{\frac n2}\int_{\R^n}e^{-\frac{\pi^2}{\eta}|\xi|^2}e^{2\pi i(x-y)\cdot\xi}\,d\xi.
	\end{align*}
	By the integrability assumption, we can apply Fubini's theorem and obtain
	\begin{equation}\label{eq:measure-mass-2}
		\begin{split}
			\int_{\R^n}\int_{\R^n}\frac{g(x)\cdot g(y)}{|x-y|^s}\,d|\mu|(x)\,d|\mu|(y)
			&=\frac{1}{\Gamma(\frac s2)}\int_0^{+\infty}\eta^{\frac s2-1}\Big(\frac\pi\eta\Big)^{\frac n2}
			\int_{\R^n}e^{-\frac{\pi^2}{\eta}|\xi|^2}\,|\mathscr{F}[\mu](\xi)|^2\,d\xi\,d\eta\\
			&=c(s,n)\int_{\R^n}|\mathscr{F}[\mu](\xi)|^2\,|\xi|^{s-n}\,d\xi ,
		\end{split}
	\end{equation}
	where in the last equality we integrated in $\eta$, with the change of variables
	$u=\pi^2|\xi|^2/\eta$. The claim follows from Subsection~\ref{subsec:measures} and
	Theorem~\ref{thm:mass-characterization}.
\end{proof}

\section{Some properties of the fractional quadratic mass}\label{subsec:mass-properties}

\subsection{Semicontinuity}
The first property we show is the lower semicontinuity for weak convergence.

\begin{lemma}\label{lem:lsc}
Let $s\in(0,n)$, let $\{T_j\}_{j\in\N}\subset\mathcal{C}^k_s$ and $T\in\mathcal{S}_k$
be such that $T_j\weakstar T$ in $\mathcal{S}_k$. Then $\mathrm{M}_s(T)\le\liminf_{j\to+\infty}\mathrm{M}_s(T_j)$.
\end{lemma}
\begin{proof}
We may assume that the $\liminf$ is finite and, up to a subsequence, that it is a
limit. By \eqref{eq:mass-characterization}, $\{\widehat{T_j}\}_{j}$ is bounded in
$L^2_s$, and, up to a further subsequence, $\widehat{T_j}\weakly f$ weakly in
$L^2_s$. For every $\varphi\in\mathcal{S}^k_\C$, by \eqref{eq:weak-pairing},
\[
\mathscr{F}[T](\varphi)=\lim_{j\to+\infty}T_j(\mathscr{F}[\varphi])
=\lim_{j\to+\infty}\int_{\R^n}\langle\varphi,\widehat{T_j}\rangle\,d\xi
=\int_{\R^n}\langle\varphi,f\rangle\,d\xi .
\]
Hence $\mathscr{F}[T]$ is represented by $f\in L^2_s$, and, by
Theorem~\ref{thm:mass-characterization},
$\mathrm{M}_s(T)=c(s,n)\|f\|_s^2\le\liminf_j c(s,n)\|\widehat{T_j}\|^2_s=\liminf_j\mathrm{M}_s(T_j)$.
\end{proof}

\subsection{Currents whose boundary has finite fractional mass}


We characterize the $n$-dimensional currents with compact support whose boundary has finite fractional quadratic mass. Given an open set $U\subset\R^n$ and $s\in(0,1)$, we denote by $H^{s}_0(U)$ the closure of
$C^\infty_c(U)$ with respect to the norm $\|u\|_{L^2}+[u]_{H^{s}}$, see
\eqref{eq:gagliardo-fourier}, and we refer to \cite{DiNPV2012, LeoniBook2023}
for its properties.
\begin{proposition}\label{prop:perimeter-boundary-mass}
Let $s\in(0,1)$, with $n-2+2s>0$, and let $T\in\mathcal{S}_n$ have compact support contained in an open bounded set $U\subset\R^n$ and satisfy
$\pa T\in\mathcal{C}^{n-1}_{n-2+2s}$. Then $T$ is represented by
$a\,e_1\wedge\dots\wedge e_n$, with $a\in H^{s}_0(U)$.
\end{proposition}

\begin{proof}
The current $T_\delta=T*\rho_\delta$ is represented by $a_\delta\,e_1\wedge\dots\wedge e_n$, with $a_\delta\in C^\infty_c(\R^n)$.
Since $\supp(T)$ is a compact set contained in the bounded open set $U$, for $\delta$ sufficiently small $\supp(a_\delta)\subset U$. Using $\pa(T_\delta)=(\pa T)_\delta$, by \eqref{eq:mollification-proof-3} applied to $\pa T$ and by
\eqref{eq:mass-characterization},
$$\mathrm{M}_{n-2+2s}(\pa(T_\delta))\le\mathrm{M}_{n-2+2s}(\pa T).$$
We can then use Lemma~\ref{lem:fourier-boundary} and \eqref{eq:vector-ids},
\begin{equation*}
\widehat{\pa(T_\delta)}(\xi)=-2\pi i\,\mathscr{F}[a_\delta]\,(e_1\wedge\dots\wedge e_n)\contr\xi^\flat\quad \text{and}\quad|\widehat{\pa(T_\delta)}(\xi)|^2=4\pi^2|\xi|^2|\mathscr{F}[a_\delta](\xi)|^2.
\end{equation*}
Hence, by \eqref{eq:gagliardo-fourier} and \eqref{eq:mass-characterization},
\begin{equation}\label{eq:perimeter-proof-5}
	\begin{split}
	[a_\delta]^2_{H^{s}}&=\tilde c(s,n)\int_{\R^n}|\xi|^{2s}|\mathscr{F}[a_\delta]|^2\,d\xi
	=\frac{\tilde c(s,n)}{4\pi^2c(n-2+2s,n)}\,\mathrm{M}_{n-2+2s}(\pa(T_\delta))\\
	&\le C(n,s)\,\mathrm{M}_{n-2+2s}(\pa T).
	\end{split}
\end{equation}
By the Poincar\'e inequality in $H^{s}_0(U)$ (see \cite{LeoniBook2023}), the family
$\{a_\delta\}$ is bounded in $H^{s}_0(U)$. By the fractional Rellich--Kondrachov
theorem (see \cite{DiNPV2012}), up to a subsequence $a_\delta\to a$ in $L^2(U)$ and
weakly in $H^{s}_0(U)$, and, since $T_\delta\weakstar T$, the current $T$ is
represented by $a\,e_1\wedge\dots\wedge e_n$.
\end{proof}

\subsection{Fractional mass and dimensionality}

A nonzero Radon measure $\mu$ (with values in a finite-dimensional
space) is $\beta$-uniform, for some $\beta>0$, if there exist $c,r_0>0$ such that
\begin{equation}\label{eq:uniform-measure}
	0<|\mu|(B_r(x))\le c\,r^\beta\qquad\text{for every }x\in\supp(\mu)\text{ and }r\in (0,r_0),
\end{equation}
see \cite[Chapter~14]{MattilaBook}.

\begin{lemma}\label{lem:uniform-measure-mass}
Let $\mu$ be a $\beta$-uniform $\Lambda_k(\R^n)$-valued measure with finite total
variation. Then $T_\mu\in\mathcal{C}^k_s$ for every $s\in(0,\beta)$.
\end{lemma}
\begin{proof}
Let $x\in\supp(\mu)$. By the layer cake formula and \eqref{eq:uniform-measure},
\begin{equation}\label{eq:uniform-measure-proof-1}
	\begin{split}
	\int_{\R^n}\frac{d|\mu|(y)}{|x-y|^s}&=s\int_0^{+\infty}r^{-s-1}|\mu|(B_r(x))\,dr\\
	&\le s\,c\int_0^{r_0}r^{\beta-s-1}\,dr+s\,|\mu|(\R^n)\int_{r_0}^{+\infty}r^{-s-1}\,dr<+\infty ,
	\end{split}
\end{equation}
uniformly in $x$. Hence
\begin{equation}\label{eq:uniform-measure-proof-2}
	(x,y)\mapsto|x-y|^{-s}\in L^1_{|\mu|\otimes|\mu|}(\R^n\times\R^n),
\end{equation}
and the claim follows from Proposition~\ref{lem:measure-mass}.
\end{proof}

We now show that the support of a nonzero current with finite $s$-fractional
quadratic mass cannot be contained in a compact set with finite
$\mathcal{H}^s$-measure. We recall some notions from potential theory; see
\cite{AdamsHedbergBook}. For $\sigma>0$ and $f\in\mathcal{S}(\R^n)$ we set
\begin{equation}\label{eq:bessel-norm}
	\|f\|^2_{L^{\sigma,2}}:=\int_{\R^n}(1+4\pi^2|\xi|^2)^\sigma\,|\widehat f(\xi)|^2\,d\xi ,
\end{equation}
which, with our normalization of the Fourier transform, is the norm of the Bessel
potential space $L^{\sigma,2}(\R^n)$, see \cite[Section~1.2]{AdamsHedbergBook}.
For a compact set $K\subset\R^n$ we consider the $(\sigma,2)$-capacity
\cite[Definition~2.2.6]{AdamsHedbergBook} and its variant
\cite[Definition~2.7.1]{AdamsHedbergBook}
\begin{equation}\label{eq:bessel-capacity}
	\begin{split}
		C_{\sigma,2}(K)&:=\inf\big\{\|\varphi\|^2_{L^{\sigma,2}}:\ \varphi\in\mathcal{S}(\R^n),\ \varphi\text{ real},\ \varphi\ge1\text{ on }K\big\},\\
		N_{\sigma,2}(K)&:=\inf\big\{\|\varphi\|^2_{L^{\sigma,2}}:\ \varphi\in\mathcal{S}(\R^n),\ \varphi\text{ real},\ \varphi=1\text{ in a neighbourhood of }K\big\}.
	\end{split}
\end{equation}
By \cite[Corollary~3.3.4]{AdamsHedbergBook}, there exists $A=A(n,\sigma)>0$ such
that
\begin{equation}\label{eq:capacity-comparison}
	C_{\sigma,2}(K)\le N_{\sigma,2}(K)\le A\,C_{\sigma,2}(K)\qquad\text{for every compact set }K\subset\R^n.
\end{equation}
\begin{proposition}\label{prop:support-Hs}
Let $s\in(0,n)$, let $K\subset\R^n$ be a compact set with $\mathcal{H}^s(K)<+\infty$,
and let $T\in\mathcal{C}^k_s$ with $\supp(T)\subset K$. Then $T=0$.
\end{proposition}
\begin{proof}
Set $\sigma:=\frac{n-s}{2}\in(0,\frac n2)$.

\textit{Claim 1: there exist real $\varphi_j\in\mathcal{S}(\R^n)$, $j\in\N$, with
$\varphi_j=1$ in a neighbourhood of $K$ and $\|\varphi_j\|_{L^{\sigma,2}}\to0$.}
Since $\mathcal{H}^{n-2\sigma}(K)=\mathcal{H}^s(K)<+\infty$, by
\cite[Theorem~5.1.9]{AdamsHedbergBook} (with $p=2$ and $\alpha=\sigma$) we have
$C_{\sigma,2}(K)=0$, hence $N_{\sigma,2}(K)=0$ by \eqref{eq:capacity-comparison}.

\textit{Claim 2: for every $\varphi,\psi\in\mathcal{S}(\R^n)$,}
\begin{equation}\label{eq:support-proof-1}
	[\varphi\psi]_{\dot H^\sigma}\le\pi^{-\sigma}\big\|(1+4\pi^2|\cdot|^2)^{\frac\sigma2}\widehat\psi\big\|_{L^1}\,\|\varphi\|_{L^{\sigma,2}} .
\end{equation}
Let $f(\xi):=(1+4\pi^2|\xi|^2)^{1/2}$. Since $|\xi|^2\le2|\xi-\eta|^2+2|\eta|^2$, we
have $f(\xi)^\sigma\le2^{\frac\sigma2}f(\xi-\eta)^\sigma f(\eta)^\sigma$ (Peetre's
inequality). Since $\mathscr{F}[\varphi\psi]=\mathscr{F}[\varphi]*\mathscr{F}[\psi]$,
Young's inequality gives
$\|\varphi\psi\|_{L^{\sigma,2}}\le2^{\frac\sigma2}\|f^\sigma\mathscr{F}[\psi]\|_{L^1}\|\varphi\|_{L^{\sigma,2}}$,
and \eqref{eq:support-proof-1} follows from $(2\pi|\xi|)^{2\sigma}\le f(\xi)^{2\sigma}$.

\textit{Conclusion.} By Theorem~\ref{thm:mass-characterization},
$|T(\omega)|\le C[\omega]_{\dot H^\sigma}$ for every $\omega\in\mathcal{S}^k$. Let
$\omega=\sum_\alpha\omega^\alpha dx^\alpha\in\mathcal{S}^k$. Since $\varphi_j=1$ in a
neighbourhood of $K\supset\supp(T)$, we have $T((1-\varphi_j)\omega)=0$, and, by
\eqref{eq:support-proof-1},
\[
\begin{split}
|T(\omega)|&=|T(\varphi_j\omega)|\le C\Big(\sum_\alpha[\varphi_j\omega^\alpha]^2_{\dot H^\sigma}\Big)^{\frac12}\\
&\le C(n,s)\Big(\sum_\alpha\big\|(1+4\pi^2|\cdot|^2)^{\frac\sigma2}\mathscr{F}[\omega^\alpha]\big\|^2_{L^1}\Big)^{\frac12}\|\varphi_j\|_{L^{\sigma,2}}\to0 .
\end{split}
\]
Hence $T=0$.
\end{proof}

\begin{corollary}\label{cor:support-Hk}
Let $k\in\{1,\dots,n\}$, let $E\subset\R^n$ be compact with
$0<\mathcal{H}^k(E)<+\infty$, and let
$g\in L^1_{\mathcal{H}^k\mrestr E}(\R^n,\Lambda_k(\R^n))$
be nonzero $\mathcal{H}^k$-a.e. on $E$. Then $\mathrm{M}_s(T_{g\mathcal{H}^k\mrestr E})=+\infty$
for every $s\in[k,n)$.
\end{corollary}

\begin{proof}
The current $T_{g\mathcal{H}^k\mrestr E}$ is nonzero and supported in
$E$. If $s\ge k$, then $\mathcal{H}^s(E)<+\infty$, and
Proposition~\ref{prop:support-Hs} implies that
$\mathrm{M}_s(T_{g\mathcal{H}^k\mrestr E})=+\infty$.
\end{proof}


\subsection{Fractional mass and flat norm}

We now show how the flat norm of a compactly supported current is controlled by
its normal mass and its $s$-fractional quadratic mass. We recall the definitions
of mass, normal mass and flat norm.
\begin{definition}\label{def:flat-norm}
Let $T\in\mathcal{S}_k$ have compact support. We set
\begin{align*}
	\mathrm{M}(T)&:=\sup\big\{T(\omega):\ \omega\in\mathcal{S}^k,\ \|\omega\|_{L^\infty}\le1\big\},\qquad\mathrm{N}(T):=\mathrm{M}(T)+\mathrm{M}(\pa T),\\
	\mathbb{F}(T)&:=\sup\big\{T(\omega):\ \omega\in\mathcal{S}^k,\ \|\omega\|_{L^\infty}\le1,\ \|d\omega\|_{L^\infty}\le1\big\}.
\end{align*}
\end{definition}
Since $T$ has compact support, it is equivalent to test with compactly supported
forms in Definition~\ref{def:flat-norm}. We recall a classical estimate, see
\cite[4.1.18]{FedererBook}.
\begin{lemma}\label{lem:flat-mollification}
Let $T\in\mathcal{S}_k$ have compact support and $\mathrm{N}(T)<+\infty$. Then
\begin{equation}\label{eq:flat-mollification}
	\mathbb{F}(T-T*\rho_\delta)\le\delta\,\mathrm{N}(T)\qquad\text{for every }\delta\in(0,1).
\end{equation}
\end{lemma}

Let $\rho$ be a standard mollifier. We set 
\begin{equation}\label{eq:A-rho-s}
	A_\rho:=\sup_{s\in (0,n), \,  \eta\in\R^n}|\widehat\rho(\eta)|^2\,|\eta|^{n-s}<+\infty .
\end{equation}

\begin{lemma}\label{lem:mass-mollification}
Let $s\in(0,n)$, and let $T\in\mathcal{C}^k_s$ with $\supp(T)\subset\overline{B_R}$
for some $R>0$. 
Then, for every $\delta\in(0,1)$, $T_\delta=T*\rho_\delta$ satisfies $\supp(T_\delta)\subset B_{R+1}$ and
\begin{equation}\label{eq:mass-mollification}
	\mathrm{M}(T_\delta)
	\le\Big(\frac{A_{\rho}\,\mathcal{H}^n(B_{R+1})}{c(s,n)}\Big)^{\frac12}\delta^{\frac{s-n}{2}}\,\mathrm{M}_s(T)^{\frac12}.
\end{equation}
\end{lemma}
\begin{proof}
Since $T_\delta$ is represented by $t_\delta$, we have $\mathrm{M}(T_\delta)=\|t_\delta\|_{L^1}$. By
Plancherel's identity, \eqref{eq:mollification-proof-3} and
\eqref{eq:mass-characterization}, recalling also the definition of $t_\delta$ in \eqref{eq:mollified-current-function},
\begin{equation*}
	\|t_\delta\|^2_{L^2}=\int_{\R^n}\big(|\widehat\rho(\delta\xi)|^2|\xi|^{n-s}\big)\,|\widehat T(\xi)|^2|\xi|^{s-n}\,d\xi
	\le A_{\rho}\,\delta^{s-n}\,\|\widehat T\|_s^2=\frac{A_{\rho}}{c(s,n)}\,\delta^{s-n}\,\mathrm{M}_s(T),
\end{equation*}
and the claim follows from the Cauchy--Schwarz inequality on $B_{R+1}$.
\end{proof}
\begin{proposition}\label{prop:flat-interpolation}
Let $s\in(0,n)$, and let $T\in\mathcal{C}^k_s$ with $\supp(T)\subset\overline{B_R}$
for some $R>0$. Then
\begin{equation}\label{eq:flat-interpolation}
	\mathbb{F}(T)\le C\,\mathrm{N}(T)^{\frac{n-s}{n-s+2}}\,\mathrm{M}_s(T)^{\frac{1}{n-s+2}},\qquad
	C:=2\Big(\frac{A_{\rho}\,\mathcal{H}^n(B_{R+1})}{c(s,n)}\Big)^{\frac{1}{n-s+2}},
\end{equation}
where $A_{\rho}$ is the constant defined in \eqref{eq:A-rho-s}.
\end{proposition}
\begin{proof}
We may assume that $\mathrm{N}(T)$ and $\mathrm{M}_s(T)$ are finite and nonzero. Set
$\vartheta:=\frac{n-s}{2}$, $a:=\big(A_{\rho}\mathcal{H}^n(B_{R+1})/c(s,n)\big)^{1/2}\mathrm{M}_s(T)^{1/2}$
and $b:=\mathrm{N}(T)$. By Lemmas~\ref{lem:flat-mollification}
and~\ref{lem:mass-mollification}, for every admissible $\omega$ in the definition of
$\mathbb{F}(T)$ we have
$T(\omega)\le\mathrm{M}(T_\eps)+\mathbb{F}(T-T_\eps)\le a\,\eps^{-\vartheta}+b\,\eps$, whence
\begin{equation}\label{eq:flat-interpolation-proof}
	\mathbb{F}(T)\le a\,\eps^{-\vartheta}+b\,\eps\qquad\text{for every }\eps\in(0,1).
\end{equation}
The right-hand side of \eqref{eq:flat-interpolation-proof}, as a function of
$\eps\in(0,+\infty)$, attains its minimum
$c_\vartheta\,a^{\frac1{1+\vartheta}}b^{\frac\vartheta{1+\vartheta}}$, with
$c_\vartheta:=(1+\vartheta)\vartheta^{-\frac\vartheta{1+\vartheta}}$, at
$\eps_0:=(\vartheta a/b)^{\frac1{1+\vartheta}}$. If $\eps_0<1$ we choose $\eps=\eps_0$.
If $\eps_0\ge1$, then $b\le\vartheta a$, and since $\mathbb{F}(T)\le\mathrm{N}(T)=b$ we
get
$$\mathbb{F}(T)\le b^{\frac1{1+\vartheta}}b^{\frac\vartheta{1+\vartheta}}\le\vartheta^{\frac1{1+\vartheta}}a^{\frac1{1+\vartheta}}b^{\frac\vartheta{1+\vartheta}}\le c_\vartheta\,a^{\frac1{1+\vartheta}}b^{\frac\vartheta{1+\vartheta}}.$$
In both cases \eqref{eq:flat-interpolation} follows, since $c_\vartheta\le2$ and
$\frac{1}{1+\vartheta}=\frac{2}{n-s+2}$.
\end{proof}

\subsection{Compactness}

We conclude with a compactness result for currents with equibounded fractional quadratic mass and equibounded supports.

\begin{theorem}\label{prop:compactness}
Let $s\in(0,n)$, $R>0$, and let $\{T^j\}_{j\in\N}\subset\mathcal{C}^k_s$ satisfy $\supp(T^j)\subset\overline{B_R}$ for every $j$ and
$M:=\sup_j\mathrm{M}_s(T^j)<+\infty$. Then there exist a subsequence (not relabeled)
and $T\in\mathcal{C}^k_s$ with $\supp(T)\subset\overline{B_R}$ such that, as
$j\to+\infty$:
\begin{itemize}
	\item[1)] $T^j\weakstar T$ in $\mathcal{S}_k$;
	\item[2)] $\widehat{T^j}\to\widehat T$ locally uniformly in $\R^n$, where
	$\widehat{T^j}$ and $\widehat T$ are the smooth functions given by
	Theorem~\ref{thm:paley-wiener};
	\item[3)] $\mathrm{M}_{s'}(T^j-T)\to0$ for every $s'\in(0,s)$;
	\item[4)] if, in addition, $\sup_j\mathrm{N}(T^j)<+\infty$, then $\mathbb{F}(T^j-T)\to0$.
\end{itemize}
\end{theorem}
\begin{proof}
All convergences are understood up to subsequences, not relabeled.

1) By \eqref{eq:mass-characterization}, $\{\widehat{T^j}\}_j$ is bounded
in $L^2_s$, so that $\widehat{T^j}\weakly f$ weakly in $L^2_s$. The function $f$
satisfies \eqref{eq:fourier-real}, since the functions with this property form a
closed subspace of $L^2_s$. Let $T$ be the current defined by $f$ as in
\eqref{eq:current-from-L2}; then $T\in\mathcal{C}^k_s$, $\widehat T=f$ and, by
\eqref{eq:weak-pairing},
\begin{equation}\label{eq:compactness-proof-1}
	\lim_{j\to+\infty}T^j(\omega)=\lim_{j\to+\infty}\int_{\R^n}\langle\mathscr{F}^{-1}[\omega],\widehat{T^j}\rangle\,d\xi
	=\int_{\R^n}\langle\mathscr{F}^{-1}[\omega],\widehat T\rangle\,d\xi=T(\omega)
\end{equation}
for every $\omega\in\mathcal{S}^k$. In particular, $T(\omega)=0$ whenever
$\supp(\omega)\subset\R^n\setminus\overline{B_R}$, that is,
$\supp(T)\subset\overline{B_R}$.

\medskip

2) Let $\varphi\in C^\infty_c(\R^n,[0,1])$ with $\varphi=1$ on $B_{R+1}$.
By Theorem~\ref{thm:paley-wiener},
\begin{equation}\label{eq:compactness-proof-2}
\widehat{T^j}(\xi)=\sum_\alpha T^j(\omega_{\xi,\alpha})\,e_\alpha,\qquad
\widehat T(\xi)=\sum_\alpha T(\omega_{\xi,\alpha})\,e_\alpha,\qquad
\omega_{\xi,\alpha}(z):=\varphi(z)\,e^{-2\pi i\xi\cdot z}\,dz^\alpha.
\end{equation}
By the Banach--Steinhaus theorem, there exist $C>0$ and a continuous
seminorm $p$ on $\mathcal{S}^k_\C$ such that
$|T^j(\omega)|\le C\,p(\omega)$ for every
$\omega\in\mathcal{S}^k_\C$ and $j\in\N$.
Let $\tilde R>0$ and choose $\xi_j\in\overline{B_{\tilde R}}$ such that
\[
\max_{\overline{B_{\tilde R}}}|\widehat{T^j}-\widehat T|
=|\widehat{T^j}(\xi_j)-\widehat T(\xi_j)|.
\]
Up to passing to a subsequence, we may assume that $\xi_j\to\bar\xi$.
For every $\alpha$, we have
\[
\begin{aligned}
(T^j-T)(\omega_{\xi_j,\alpha}) 
=T^j(\omega_{\xi_j,\alpha}-\omega_{\bar\xi,\alpha})
 +(T^j-T)(\omega_{\bar\xi,\alpha})
 +T(\omega_{\bar\xi,\alpha}-\omega_{\xi_j,\alpha}).
\end{aligned}
\]
Consequently,
\[
\begin{aligned}
& \max_{\overline{B_{\tilde R}}}|\widehat{T^j}-\widehat T|
= |\widehat{T^j}(\xi_j)-\widehat T(\xi_j)|\\
&\leq\sum_\alpha\Big(
C\,p(\omega_{\xi_j,\alpha}-\omega_{\bar\xi,\alpha})
+|(T^j-T)(\omega_{\bar\xi,\alpha})|
+|T(\omega_{\bar\xi,\alpha}-\omega_{\xi_j,\alpha})|
\Big)\longrightarrow0.
\end{aligned}
\]
Indeed, $\omega_{\xi_j,\alpha}\to\omega_{\bar\xi,\alpha}$
in $\mathcal{S}^k_\C$, so the first and third terms tend to zero,
while the second tends to zero by Step~1.


\medskip 

3) Let $s'\in(0,s)$ and $\rho>0$. By Step~1 and
Lemma~\ref{lem:lsc}, we have
\[
\|\widehat{T^j}-\widehat T\|_s^2
\leq 2\|\widehat{T^j}\|_s^2+2\|\widehat T\|_s^2
\leq \frac{4M}{c(s,n)}.
\]
Splitting the integral defining $\|\widehat{T^j}-\widehat T\|_{s'}^2$
over $B_\rho$ and $\R^n\setminus B_\rho$, and using
\[
|\xi|^{s'-n}\leq\rho^{s'-s}|\xi|^{s-n}
\qquad\text{for }|\xi|\geq\rho,
\]
we obtain
\begin{equation}\label{eq:compactness-proof-3}
\begin{aligned}
\|\widehat{T^j}-\widehat T\|^2_{s'}
\leq
\max_{\overline{B_\rho}}|\widehat{T^j}-\widehat T|^2
\int_{B_\rho}|\xi|^{s'-n}\,d\xi
\quad+\frac{4M}{c(s,n)}\,\rho^{s'-s}.
\end{aligned}
\end{equation}
By Step~2, the first term tends to zero as $j\to\infty$,
whereas the second can be made arbitrarily small by choosing
$\rho$ sufficiently large. Hence
$\widehat{T^j}\to\widehat T$ strongly in $L^2_{s'}$.


\medskip 

4) Let $s'\in(0,s)$. By Proposition~\ref{prop:flat-interpolation} with
$s'$ in place of $s$, and since $\mathrm{N}(T)\le\liminf_j\mathrm{N}(T^j)$ by
Step 1,
$\mathbb{F}(T^j-T)\le C\,\mathrm{N}(T^j-T)^{\frac{n-s'}{n-s'+2}}\mathrm{M}_{s'}(T^j-T)^{\frac{1}{n-s'+2}}\to0$
by Step 3.
\end{proof}

\section{Asymptotic behavior and first variation}\label{sec:asymptotics}

In this section we study the fractional quadratic mass of currents carried by
compact $k$-dimensional surfaces, and its behavior as the exponent
$s=k-1+s'$, with $s'\in(0,1)$, approaches the endpoints of the interval $(k-1,k)$.

\emph{Setting and notation.} Throughout this section, $\Sigma\subset\R^n$
is a compact embedded $k$-dimensional oriented submanifold without boundary,
of class $C^1$ (or $C^2$, when explicitly stated), with
$k\in\{1,\dots,n\}$. We set
\[
\mu_\Sigma:=\mathcal{H}^k\mrestr\Sigma,
\qquad
\mu:=\mu_\Sigma\otimes\mu_\Sigma.
\]
For $x\in\Sigma$, we denote by $T_x\Sigma$ the tangent space, and by
$P_\Sigma(x)$ and $Q_\Sigma(x):=I-P_\Sigma(x)$ the orthogonal
projections onto $T_x\Sigma$ and $(T_x\Sigma)^\perp$, respectively.
We also let $\tau_1(x),\dots,\tau_k(x)$ be an orthonormal basis of
$T_x\Sigma$.
A continuous orientation of $\Sigma$ is a continuous choice of an
orientation of $T_x\Sigma$ at every $x\in\Sigma$; we denote by
\[
\sigma_\Sigma(x):=\tau_1(x)\wedge\dots\wedge\tau_k(x)
\]
the corresponding unit simple $k$-vector, where the orthonormal
basis is chosen consistently with the orientation. Thus,
$\sigma_\Sigma$ is a continuous unit section of
$\Lambda_k(T\Sigma)$.

For a bounded Borel map
$g\colon\Sigma\to\Lambda_k(\R^n)$, we write
$T_g:=T_{g\mu_\Sigma}$ (see Subsection~\ref{subsec:measures}).
In particular,  we can take
$g=\sigma_\Sigma$ and define
\[
\mathrm{M}_s(\Sigma):=\mathrm{M}_s(T_{\sigma_\Sigma}).
\]

Since $\Sigma$ is compact and of class $C^1$,
\begin{equation}\label{eq:density}
	\lim_{r\to0^+}\frac{\mathcal{H}^k(\Sigma\cap B_r(x))}{r^k}=\omega_k
	\qquad\text{uniformly in }x\in\Sigma ,
\end{equation}
so that $\mathcal{H}^k(\Sigma\cap B_r(x))\le c\,r^k$ for every $x\in\Sigma$ and $r>0$,
for some $c>0$. Arguing as in \eqref{eq:uniform-measure-proof-1}, we deduce that for $b\in (0,k)$
\begin{equation}\label{eq:second-order-uniform}
	\sup_{x\in\Sigma}
	\int_\Sigma
\frac{d\mathcal{H}^k(y)}{|x-y|^b}
\leq \frac{c}{k-b}.
\end{equation}
In particular, since $|g\mu_\Sigma|\le\|g\|_{L^\infty}\mu_\Sigma$, by
Proposition~\ref{lem:measure-mass}, for every $s\in(0,k)$ we have $T_g\in\mathcal{C}^k_s$ and
\begin{equation}\label{eq:surface-mass}
	\mathrm{M}_s(T_g)=\int_{\Sigma}\int_{\Sigma}\frac{g(x)\cdot g(y)}{|x-y|^s}\,d\mu(x,y).
\end{equation}

\subsection{The limit $s'\to1^-$}
\begin{theorem}\label{prop:concentration}
Let $g\colon\Sigma\to\Lambda_k(\R^n)$ be continuous. Then
\begin{equation}\label{eq:concentration}
	\lim_{s'\to1^-}(1-s')\,\mathrm{M}_{k-1+s'}(T_g)=k\omega_k\int_\Sigma|g|^2\,d\mathcal{H}^k .
\end{equation}
In particular,  
\begin{equation}\label{puredue}
(1-s')\,\mathrm{M}_{k-1+s'}(\Sigma)\to k\omega_k\mathcal{H}^k(\Sigma).
\end{equation}

\end{theorem}
\begin{proof}
We first show that
\begin{equation}\label{eq:concentration-proof-6}
	\lim_{s'\to1^-}(1-s')\int_\Sigma\frac{d\mathcal{H}^k(y)}{|x-y|^{k-1+s'}}=k\omega_k
	\qquad\text{uniformly in }x\in\Sigma .
\end{equation}
Let $\eta>0$, and let $r_0\in(0,1)$ be such that
$|\mathcal{H}^k(\Sigma\cap B_r(x))r^{-k}-\omega_k|\le\eta$ for every $x\in\Sigma$ and
$r\in(0,r_0)$, see \eqref{eq:density}.  By the layer cake formula,
\begin{equation}\label{eq:concentration-proof-7}
\begin{aligned}
\int_\Sigma\frac{d\mathcal{H}^k(y)}{|x-y|^{k-1+s'}}
&=(k-1+s')\int_\Sigma
\int_{|x-y|}^{+\infty}\frac{dr}{r^{k+s'}}
\,d\mathcal{H}^k(y)\\
&=(k-1+s')\Bigg(
\int_0^{r_0}r^{-s'}
\frac{\mathcal{H}^k(\Sigma\cap B_r(x))}{r^k}\,dr
+\int_{r_0}^{+\infty}
\frac{\mathcal{H}^k(\Sigma\cap B_r(x))}{r^{k+s'}}\,dr
\Bigg) \, .
\end{aligned}
\end{equation}
For $s'\in[\frac12,1)$ the last integral is bounded by $2\mathcal{H}^k(\Sigma)\,r_0^{-k}$, while
$(1-s')\int_0^{r_0}r^{-s'}\,dr=r_0^{1-s'}\to1$; hence the $\limsup$ and the
$\liminf$ of the left-hand side of \eqref{eq:concentration-proof-6} lie in
$[k(\omega_k-\eta),k(\omega_k+\eta)]$, uniformly in $x$, and
\eqref{eq:concentration-proof-6} follows.

By \eqref{eq:surface-mass}, writing $g(x)\cdot g(y)=|g(x)|^2+g(x)\cdot(g(y)-g(x))$,
we get
\[
\mathrm{M}_{k-1+s'}(T_g)=\int_\Sigma|g(x)|^2\int_\Sigma\frac{d\mathcal{H}^k(y)}{|x-y|^{k-1+s'}}\,d\mathcal{H}^k(x)
+\int_\Sigma\int_\Sigma\frac{g(x)\cdot(g(y)-g(x))}{|x-y|^{k-1+s'}}\,d\mu(x,y).
\]
By \eqref{eq:concentration-proof-6}, the first term multiplied by $(1-s')$
converges to the right-hand side of \eqref{eq:concentration}. By \eqref{eq:second-order-uniform}, and since $g$ is uniformly continuous (set $\omega_\delta$ its modulus of continuity),  the absolute value of the second one is bounded, for $s'\in[\frac12,1)$, by $c_1 \omega_\delta (1-s')^{-1} + c_{2,\delta}$. This, by the arbitrariness of $\delta$, proves \eqref{eq:concentration}.

Finally, \eqref{puredue} follows by taking $g:= \sigma_\Sigma$ .

\end{proof}

We now compute the first variation of $\mathrm{M}_s(\Sigma)$, and we study its
behavior as $s'\to1^-$. We follow the notation of \cite{CFJKSD,KKSDELA}. For
$X\in C^1(\R^n,\R^n)$ and $x\in\Sigma$, the tangential divergence of $X$ is
\begin{equation}\label{eq:tangential-divergence}
	\div_\Sigma X(x):={\rm tr}\big(\nabla X(x)P_\Sigma(x)\big)=\sum_{i=1}^k\tau_i(x)\cdot\nabla X(x)\tau_i(x).
\end{equation}
Given a linear map $A\colon\R^n\to\R^n$, we denote by
$\Lambda_kA\colon\Lambda_k(\R^n)\to\Lambda_k(\R^n)$ the linear map such that
\begin{equation}\label{laka}
\Lambda_kA(v_1\wedge\dots\wedge v_k)=Av_1\wedge\dots\wedge Av_k.
\end{equation}
Let $X\in C^1(\R^n,\R^n)$; we set
$$
L_X\sigma_\Sigma:=\frac{d}{dt}\Big|_{t=0}\Lambda_k\big(I+t\nabla X\big)\sigma_\Sigma. 
$$
A direct computation yields
$$
L_X\sigma_\Sigma	=\sum_{i=1}^k\tau_1\wedge\dots\wedge\tau_{i-1}\wedge\nabla X\tau_i\wedge\tau_{i+1}\wedge\dots\wedge\tau_k .
$$
Since $\tau_1,\dots,\tau_k$ are orthonormal, the scalar product of two simple
$k$-vectors being the determinant of the Gram matrix, we have
\begin{equation}\label{eq:lie-derivative-divergence}
	L_X\sigma_\Sigma\cdot\sigma_\Sigma=\sum_{i=1}^k\nabla X\tau_i\cdot\tau_i=\div_\Sigma X,
	\qquad |L_X\sigma_\Sigma|\le k\|\nabla X\|_{L^\infty}.
\end{equation}
\begin{proposition}\label{prop:first-variation}
Let  $s\in(0,k)$ and $X\in C^\infty_c(\R^n,\R^n)$, let
$(\Psi_t)_{t\in\R}$ be the flow of $X$, that is,
\begin{equation}\label{eq:flow}
	\pa_t\Psi_t(x)=X(\Psi_t(x)),\qquad\Psi_0(x)=x,
\end{equation}
and let $\Sigma_t:=\Psi_t(\Sigma)$, with the orientation induced by $\Psi_t$. Then
$t\mapsto\mathrm{M}_s(\Sigma_t)$ is differentiable at $t=0$, and
\begin{equation}\label{eq:first-variation}
	\begin{split}
		\delta\mathrm{M}_s(\Sigma)[X]:=\frac{d}{dt}\Big|_{t=0}\mathrm{M}_s(\Sigma_t)
		&=2\int_\Sigma\int_\Sigma\frac{L_X\sigma_\Sigma(x)\cdot\sigma_\Sigma(y)}{|x-y|^s}\,d\mu(x,y)\\
		&\quad-s\int_\Sigma\int_\Sigma\frac{(x-y)\cdot(X(x)-X(y))}{|x-y|^{s+2}}\,\sigma_\Sigma(x)\cdot\sigma_\Sigma(y)\,d\mu(x,y).
	\end{split}
\end{equation}
\end{proposition}
\begin{proof}
Each $\Sigma_t$ is a compact embedded $C^1$ submanifold, so that
$\mathrm{M}_s(\Sigma_t)$ is given by \eqref{eq:surface-mass}. The orientation and
the tangential Jacobian of $\Psi_t$ are (recall the definition of $\Lambda_k$ in \eqref{laka})
\begin{equation}\label{eq:pushforward-orientation}
	\sigma_{\Sigma_t}(\Psi_t(x))=\frac{\Lambda_k\nabla\Psi_t(x)\,\sigma_\Sigma(x)}{|\Lambda_k\nabla\Psi_t(x)\,\sigma_\Sigma(x)|},
	\qquad J_\Sigma\Psi_t(x)=|\Lambda_k\nabla\Psi_t(x)\,\sigma_\Sigma(x)| .
\end{equation}
Hence, by the area formula (see \cite{FedererBook, MaggiBook, SimonBook}),
\begin{equation}\label{eq:first-variation-integrand}
	\mathrm{M}_s(\Sigma_t)=\int_\Sigma\int_\Sigma F(t,x,y)\,d\mu(x,y),\qquad
	F(t,x,y):=\frac{\Lambda_k\nabla\Psi_t(x)\,\sigma_\Sigma(x)\cdot\Lambda_k\nabla\Psi_t(y)\,\sigma_\Sigma(y)}{|\Psi_t(x)-\Psi_t(y)|^s}.
\end{equation}
There exists $\Lambda\ge1$ such that, for every $|t|\le1$ and $x,y\in\R^n$,
\begin{equation}\label{eq:flow-bilipschitz}
	\Lambda^{-1}|x-y|\le|\Psi_t(x)-\Psi_t(y)|\le\Lambda|x-y|,\qquad\|\nabla\Psi_t\|_{L^\infty}\le\Lambda .
\end{equation}
Since $\pa_t\nabla\Psi_t=\nabla X(\Psi_t)\nabla\Psi_t$ and
$|v_1\wedge\dots\wedge v_k|\le|v_1|\cdots|v_k|$, we get
\begin{equation}\label{eq:flow-bounds}
	|\Lambda_k\nabla\Psi_t\,\sigma_\Sigma|\le\Lambda^k,\qquad
	|\pa_t\Lambda_k\nabla\Psi_t\,\sigma_\Sigma|\le k\,\|\nabla X\|_{L^\infty}\Lambda^k ,
\end{equation}
and, since $\pa_t\Psi_t=X(\Psi_t)$,
\begin{equation}\label{eq:first-variation-proof-3}
	\pa_t|\Psi_t(x)-\Psi_t(y)|^{-s}
	=-s\,\frac{(\Psi_t(x)-\Psi_t(y))\cdot(X(\Psi_t(x))-X(\Psi_t(y)))}{|\Psi_t(x)-\Psi_t(y)|^{s+2}} .
\end{equation}
By \eqref{eq:flow-bilipschitz}, \eqref{eq:flow-bounds} and
\eqref{eq:first-variation-proof-3},
\begin{equation}\label{eq:first-variation-domination}
	|\pa_tF(t,x,y)|\le\frac{C(k,s,\Lambda,X)}{|x-y|^s}\qquad\text{for every }|t|\le1\text{ and }x\neq y ,
\end{equation}
and the right-hand side belongs to $L^1_\mu$ by \eqref{eq:second-order-uniform}.
Since the diagonal is $\mu$-negligible, we may differentiate
under the double integral defining $\mathrm{M}_s(\Sigma_t)$.
 At $t=0$ we have $\pa_t\Lambda_k\nabla\Psi_t\,\sigma_\Sigma|_{t=0}=L_X\sigma_\Sigma$,
so that
\[
\begin{split}
\pa_tF(0,x,y)&=\frac{L_X\sigma_\Sigma(x)\cdot\sigma_\Sigma(y)+\sigma_\Sigma(x)\cdot L_X\sigma_\Sigma(y)}{|x-y|^s}\\
&\quad-s\,\frac{(x-y)\cdot(X(x)-X(y))}{|x-y|^{s+2}}\,\sigma_\Sigma(x)\cdot\sigma_\Sigma(y),
\end{split}
\]
and \eqref{eq:first-variation} follows by the symmetry of $\mu$.
\end{proof}
In the next theorem we show that, as $s'\to1^-$, the rescaled first variations
converge, up to a multiplicative constant, to the first variation of the area of
$\Sigma$ (see \cite{SimonBook}). Similar techniques are employed in
\cite[Lemma~4.5 and Theorem~4.5]{DLKP22} and \cite[Lemma~3]{KPT26}.
\begin{theorem}\label{prop:first-variation-limit}
Let $\Sigma$ be  of class $C^2$, and let $X\in C^\infty_c(\R^n,\R^n)$.
Then
\begin{equation}\label{eq:first-variation-limit}
	\lim_{s'\to1^-}(1-s')\,\delta\mathrm{M}_{k-1+s'}(\Sigma)[X]=k\omega_k\int_\Sigma\div_\Sigma X\,d\mathcal{H}^k .
\end{equation}
\end{theorem}
\begin{proof}
Throughout the proof $C$ denotes a constant depending only on $k$, $\Sigma$ and
$X$, and $s'\in[\frac12,1)$. By Proposition~\ref{prop:first-variation},
$\delta\mathrm{M}_{k-1+s'}(\Sigma)[X]=\mathcal{A}_{s'}+\mathcal{B}_{s'}$, where
\begin{equation}\label{eq:first-variation-AB}
	\begin{split}
		\mathcal{A}_{s'}&:=2\int_\Sigma\int_\Sigma\frac{L_X\sigma_\Sigma(x)\cdot\sigma_\Sigma(y)}{|x-y|^{k-1+s'}}\,d\mu(x,y),\\
		\mathcal{B}_{s'}&:=-(k-1+s')\int_\Sigma\int_\Sigma\frac{(x-y)\cdot(X(x)-X(y))}{|x-y|^{k+1+s'}}\,\sigma_\Sigma(x)\cdot\sigma_\Sigma(y)\,d\mu(x,y).
	\end{split}
\end{equation}
It suffices to show that
\begin{align}
\lim_{s'\to1^-}(1-s')\mathcal{A}_{s'}
&=2k\omega_k\int_\Sigma\div_\Sigma X\,d\mathcal{H}^k,
\label{eq:first-variation-limit-A1}\\
\lim_{s'\to1^-}(1-s')\mathcal{B}_{s'}
&=-k\omega_k\int_\Sigma\div_\Sigma X\,d\mathcal{H}^k.
\label{eq:first-variation-limit-A2}
\end{align}

We shall repeatedly use that, by the regularity assumption on $\Sigma$ and
\eqref{eq:second-order-uniform} with $b=k-1$,
\begin{equation}\label{eq:first-variation-uniform}
	(1-s')\sup_{x\in\Sigma}\int_\Sigma\frac{|\sigma_\Sigma(y)-\sigma_\Sigma(x)|}{|x-y|^{k-1+s'}}\,d\mathcal{H}^k(y)\le C(1-s')\to0 .
\end{equation}

\textit{Proof of  \eqref{eq:first-variation-limit-A1}.} By
\eqref{eq:lie-derivative-divergence} we have
$$
L_X\sigma_\Sigma(x)\cdot\sigma_\Sigma(y)=\div_\Sigma X(x)+L_X\sigma_\Sigma(x)\cdot(\sigma_\Sigma(y)-\sigma_\Sigma(x)).
$$
The contribution of the first term follows from \eqref{eq:concentration-proof-6},
and that of the second one is bounded by $C(1-s')$, by
\eqref{eq:lie-derivative-divergence} and \eqref{eq:first-variation-uniform}.

\textit{Proof of  \eqref{eq:first-variation-limit-A2}.} We have
$(1-s')\mathcal{B}_{s'}=-(k-1+s')\int_\Sigma b_{s'}\,d\mathcal{H}^k$, where
\[
b_{s'}(x):=(1-s')\int_\Sigma\frac{(x-y)\cdot(X(x)-X(y))}{|x-y|^{k+1+s'}}\,\sigma_\Sigma(x)\cdot\sigma_\Sigma(y)\,d\mathcal{H}^k(y).
\]
Since $|(x-y)\cdot(X(x)-X(y))|\le\|\nabla X\|_{L^\infty}|x-y|^2$, the functions
$b_{s'}$ are uniformly bounded by \eqref{eq:concentration-proof-6}. By the
dominated convergence theorem, it suffices to show that
$b_{s'}(x)\to\omega_k\div_\Sigma X(x)$ for every $x\in\Sigma$. Writing
$\sigma_\Sigma(x)\cdot\sigma_\Sigma(y)=1+\sigma_\Sigma(x)\cdot(\sigma_\Sigma(y)-\sigma_\Sigma(x))$
and using \eqref{eq:first-variation-uniform}, we are reduced to proving that
\begin{equation}\label{eq:first-variation-pointwise}
	\lim_{s'\to1^-}(1-s')\int_\Sigma\frac{(x-y)\cdot(X(x)-X(y))}{|x-y|^{k+1+s'}}\,d\mathcal{H}^k(y)=\omega_k\div_\Sigma X(x).
\end{equation}

Fix $x\in\Sigma$, and let $\Phi\colon B'_1\to\Sigma$ be a
$C^2$ local parametrization of $\Sigma$ at $x$, injective with
injective differential, such that $\Phi(0)=x$, where $B'_1$ is
the unit ball of $\R^k$. For sufficiently small $\delta>0$, we
have
\[
\Sigma\cap B_\delta(x)\subset\Phi(B'_1).
\]
Since
\[
|(x-y)\cdot(X(x)-X(y))|\,|x-y|^{-k-1-s'}
\le C\delta^{-k}
\qquad\text{for every }y\in\Sigma\setminus\Phi(B'_1),
\]
the integral over this set, multiplied by $(1-s')$, tends to $0$
as $s'\to1^-$. Set $A:=\nabla\Phi(0)$, so that
$A(\R^k)=T_x\Sigma$, and define
\[
J\Phi(u):=\sqrt{\det(\nabla\Phi(u)^t\nabla\Phi(u))},
\qquad z(u):=\Phi(u)-x.
\]
There exists $C\ge1$, depending also on $x$ and $\Phi$, such that,
for every $u\in B'_1$,

\begin{equation}\label{eq:first-variation-taylor-3}
	\begin{gathered}
	|z(u)-Au|\le C|u|^2,\qquad|J\Phi(u)-J\Phi(0)|\le C|u|,\\
	C^{-1}|u|\le|Au|\le C|u|,\qquad C^{-1}|u|\le|z(u)|\le C|u| .
	\end{gathered}
\end{equation}
By Taylor's formula, we have
\[
z(u)=Au+O(|u|^2),\qquad
X(x+z(u))-X(x)=\nabla X(x)Au+O(|u|^2),
\]
and
\[
J\Phi(u)=J\Phi(0)+O(|u|).
\]
Consequently, using \eqref{eq:first-variation-taylor-3}, we obtain
\begin{equation}\label{eq:first-variation-taylor-2}
\big|z(u)\cdot(X(x+z(u))-X(x))\,J\Phi(u)
-Au\cdot\nabla X(x)Au\,J\Phi(0)\big|
\le C|u|^3.
\end{equation}
Moreover, by Taylor's formula and the mean value theorem,
\[
\big||z(u)|^{-(k+1+s')}-|Au|^{-(k+1+s')}\big|
\le C|u|^{-(k+s')}.
\] 
Hence, by the
area formula,
\begin{equation}\label{eq:first-variation-remainder}
	\begin{split}
	(1-s')\int_{\Phi(B'_1)}\frac{(x-y)\cdot(X(x)-X(y))}{|x-y|^{k+1+s'}}\,d\mathcal{H}^k(y)\\
	&=(1-s')\int_{B'_1}\frac{Au\cdot\nabla X(x)Au}{|Au|^{k+1+s'}}\,J\Phi(0)\,du\\
	&\quad+R_{s'},
	\end{split}
\end{equation}
with $|R_{s'}|\le C(1-s')\int_{B'_1}|u|^{2-k-s'}\,du\le C(1-s')$. Let
$M:=A^tA$, which is symmetric and positive definite, with $J\Phi(0)=\sqrt{\det M}$;
the columns of $AM^{-1/2}$ form an orthonormal basis of $T_x\Sigma$. With the
change of variables $u=M^{-1/2}v$ we have $|Au|=|v|$ and $J\Phi(0)\,du=dv$, so that
the main term in \eqref{eq:first-variation-remainder} equals
\begin{equation}\label{eq:first-variation-linear-limit}
	(1-s')\int_{M^{1/2}B'_1}\frac{v\cdot Lv}{|v|^{k+1+s'}}\,dv,\qquad
	L:=M^{-1/2}A^t\nabla X(x)AM^{-1/2}.
\end{equation}
Let $\rho_1>0$ be such that $B'_{\rho_1}\subset M^{1/2}B'_1$. The integral over
$M^{1/2}B'_1\setminus B'_{\rho_1}$ is bounded uniformly in $s'$, while, in polar coordinates,
\[
\begin{split}
(1-s')\int_{B'_{\rho_1}}\frac{v\cdot Lv}{|v|^{k+1+s'}}\,dv
&=(1-s')\int_0^{\rho_1}r^{-s'}\,dr\int_{\pa B'_1}\nu\cdot L\nu\,d\mathcal{H}^{k-1}(\nu)
\\
&=\rho_1^{1-s'}\,\omega_k\,{\rm tr}(L)\to\omega_k\,{\rm tr}(L).
\end{split}
\]
Finally, by \eqref{eq:tangential-divergence} with $\tau_i=AM^{-1/2}e_i$, we have
${\rm tr}(L)=\div_\Sigma X(x)$, and \eqref{eq:first-variation-pointwise} follows.
\end{proof}

\subsection{The next-order term as $s'\to1^-$}
Let $\Sigma$ be of class $C^2$. We denote by $B_\Sigma(x)\colon T_x\Sigma\times
T_x\Sigma\to(T_x\Sigma)^\perp$ the second fundamental form of $\Sigma$ at $x$, and
by
\begin{equation}\label{eq:mean-curvature}
	H_\Sigma(x):=\sum_{i=1}^kB_\Sigma(x)(\tau_i,\tau_i)\in(T_x\Sigma)^\perp
\end{equation}
the mean curvature vector, so that
$\int_\Sigma\div_\Sigma X\,d\mathcal{H}^k=-\int_\Sigma X\cdot H_\Sigma\,d\mathcal{H}^k$ for
every $X\in\mathrm{Lip}(\R^n,\R^n)$.
\begin{remark}\label{rem:normal-projection}
\rm
If $\Sigma$ is of class $C^2$, there exists $C>0$ such that
\begin{equation}\label{eq:normal-projection}
	|Q_\Sigma(y)(x-y)|\le C|x-y|^2\qquad\text{for every }x,y\in\Sigma .
\end{equation}
Indeed, let $\Phi$ be a local parametrization as in the proof of
Theorem~\ref{prop:first-variation-limit}, with $|\Phi(u)-\Phi(v)|\ge c|u-v|$ on
$B'_1$. If $x=\Phi(u)$ and $y=\Phi(v)$, since $Q_\Sigma(y)\nabla\Phi(v)=0$, Taylor's
formula gives
$$
|Q_\Sigma(y)(x-y)|=|Q_\Sigma(y)(\Phi(u)-\Phi(v)-\nabla\Phi(v)(u-v))|\le\frac{\|\nabla^2\Phi\|_{L^\infty}}{2c^2}|x-y|^2,
$$
and the claim follows by a covering argument.\fr
\end{remark}
\begin{theorem}\label{prop:second-order}
Let $\Sigma$ be  of class $C^2$. Then
\begin{equation}\label{eq:second-order}
	\begin{split}
		\lim_{s'\to1^-}\Big(\mathrm{M}_{k-1+s'}(\Sigma)-\frac{k\omega_k\,\mathcal{H}^k(\Sigma)}{1-s'}\Big)
		&=-\frac12\int_\Sigma\int_\Sigma\frac{|\sigma_\Sigma(x)-\sigma_\Sigma(y)|^2}{|x-y|^k}\,d\mu(x,y)\\
		&\quad+\int_\Sigma\int_\Sigma\big(1-k\log|x-y|\big)\frac{|Q_\Sigma(y)(x-y)|^2}{|x-y|^{k+2}}\,d\mu(x,y)\\
		&\quad+\int_\Sigma\int_\Sigma\frac{(x-y)\cdot H_\Sigma(y)}{|x-y|^k}\,\log|x-y|\,d\mu(x,y),
	\end{split}
\end{equation}
where all the integrals are absolutely convergent.
\end{theorem}
\begin{proof}
Throughout the proof $s'\in[\frac34,1)$ and $C$ depends only on $k$ and $\Sigma$.
Since $|\sigma_\Sigma|=1$, we have
$\sigma_\Sigma(x)\cdot\sigma_\Sigma(y)=1-\frac12|\sigma_\Sigma(x)-\sigma_\Sigma(y)|^2$, and,
by \eqref{eq:surface-mass},
\begin{equation}\label{eq:second-order-proof-0}
	\mathrm{M}_{k-1+s'}(\Sigma)=-\frac12\int_\Sigma\int_\Sigma\frac{|\sigma_\Sigma(x)-\sigma_\Sigma(y)|^2}{|x-y|^{k-1+s'}}\,d\mu
	+\int_\Sigma\int_\Sigma\frac{d\mu(x,y)}{|x-y|^{k-1+s'}} .
\end{equation}
By the regularity assumption on $\Sigma$, the integrand of the first term is
bounded by $C|x-y|^{2-k}$, and, by \eqref{eq:second-order-uniform} and dominated
convergence, the first term converges to the first term on the right-hand side of
\eqref{eq:second-order}. We now study the second term. We set, for $x\neq y$ in
$\Sigma$,
\begin{equation}\label{eq:second-order-q-h}
	q(x,y):=\frac{|Q_\Sigma(y)(x-y)|^2}{|x-y|^2},\qquad h(x,y):=(x-y)\cdot H_\Sigma(y)=Q_\Sigma(y)(x-y)\cdot H_\Sigma(y).
\end{equation}
Since $H_\Sigma$ is bounded, by \eqref{eq:normal-projection} we have
\begin{equation}\label{eq:second-order-q-h-bounds}
	0\le q(x,y)\le\min\{1,C|x-y|^2\},\qquad|h(x,y)|\le C|x-y|^2 .
\end{equation}

\textit{Claim 1: for every $x\in\Sigma$ and $\beta:=k-1+s'$,}
\begin{equation}\label{eq:second-order-proof-7}
	(1-s')\int_\Sigma\frac{d\mathcal{H}^k(y)}{|x-y|^\beta}=\int_\Sigma\frac{h(x,y)-\beta\,q(x,y)}{|x-y|^\beta}\,d\mathcal{H}^k(y).
\end{equation}
Let $\delta\in(0,1)$ be such that $\mathcal{H}^k(\Sigma\cap\pa B_\delta(x))=0$ (this
holds for all but countably many $\delta$), and consider the Lipschitz vector field
$X_\delta(y):=\max\{|y-x|,\delta\}^{-\beta}(y-x)$. If $|y-x|<\delta$, then
$\div_\Sigma X_\delta(y)=k\delta^{-\beta}$. If $|y-x|>\delta$, setting $r:=|y-x|$ and
$e:=(y-x)/r$, we have $\nabla X_\delta(y)=r^{-\beta}(I-\beta\,e\otimes e)$ and, since
$|P_\Sigma(y)e|^2=1-q(x,y)$,
\[
\div_\Sigma X_\delta(y)=r^{-\beta}\big(k-\beta(1-q(x,y))\big)=\frac{(1-s')+\beta\,q(x,y)}{|x-y|^\beta}.
\]
Since $\int_\Sigma\div_\Sigma X_\delta\,d\mathcal{H}^k=-\int_\Sigma X_\delta\cdot H_\Sigma\,d\mathcal{H}^k$, we obtain
\begin{equation}\label{eq:second-order-proof-8}
	\int_\Sigma\frac{h(x,y)\,d\mathcal{H}^k(y)}{\max\{|y-x|,\delta\}^\beta}
	=k\delta^{-\beta}\mathcal{H}^k(\Sigma\cap B_\delta(x))
	+\int_{\Sigma\setminus B_\delta(x)}\frac{(1-s')+\beta\,q(x,y)}{|x-y|^\beta}\,d\mathcal{H}^k(y).
\end{equation}
The first term on the right-hand side is bounded by $C\delta^{1-s'}$. Letting
$\delta\to0^+$ and using \eqref{eq:second-order-q-h-bounds},
\eqref{eq:second-order-uniform} and dominated convergence, we obtain
\eqref{eq:second-order-proof-7}.

\textit{Claim 2: the function}
\begin{equation}\label{eq:second-order-Theta}
	\Theta(\beta):=\int_\Sigma\int_\Sigma\frac{h(x,y)-\beta\,q(x,y)}{|x-y|^\beta}\,d\mu(x,y),
	\qquad\beta\in I:=\big[k-\tfrac14,k+\tfrac14\big],
\end{equation}
\textit{is well defined and differentiable on $I$, with}
\begin{equation}\label{eq:second-order-Theta-derivative}
	-\Theta'(k)=\int_\Sigma\int_\Sigma\big(1-k\log|x-y|\big)\frac{q(x,y)}{|x-y|^k}\,d\mu
	+\int_\Sigma\int_\Sigma\frac{h(x,y)}{|x-y|^k}\log|x-y|\,d\mu .
\end{equation}
Since $t^{1+k-\beta}(1+|\log t|)\le C$ for $t\in(0,\mathrm{diam}(\Sigma)]$ and
$\beta\in I$, by \eqref{eq:second-order-q-h-bounds} we have
\begin{equation}\label{eq:second-order-domination}
	\frac{|h(x,y)-\beta\,q(x,y)|+q(x,y)}{|x-y|^\beta}\big(1+|\log|x-y||\big)\le\frac{C}{|x-y|^{k-1}}
	\qquad\text{for every }\beta\in I,
\end{equation}
and the right-hand side belongs to $L^1_\mu$ by \eqref{eq:second-order-uniform}.
Since
\[
\pa_\beta\Big(\frac{h-\beta q}{|x-y|^\beta}\Big)=-\frac{q}{|x-y|^\beta}-\frac{h-\beta q}{|x-y|^\beta}\log|x-y|,
\]
Claim~2 follows from \eqref{eq:second-order-domination} and dominated
convergence. This also shows that the integrals in \eqref{eq:second-order} are
absolutely convergent.

\textit{Conclusion.} Integrating \eqref{eq:second-order-proof-7} in $x$ (Fubini's
theorem is justified by \eqref{eq:second-order-domination}), we get
\begin{equation}\label{eq:second-order-proof-9}
	(1-s')\int_\Sigma\int_\Sigma\frac{d\mu(x,y)}{|x-y|^{k-1+s'}}=\Theta(k-1+s').
\end{equation}
By \eqref{eq:concentration-proof-6}, the left-hand side converges to
$k\omega_k\mathcal{H}^k(\Sigma)$, and, by the continuity of $\Theta$,
$\Theta(k)=k\omega_k\mathcal{H}^k(\Sigma)$. Hence
\[
\int_\Sigma\int_\Sigma\frac{d\mu(x,y)}{|x-y|^{k-1+s'}}-\frac{k\omega_k\mathcal{H}^k(\Sigma)}{1-s'}
=\frac{\Theta(k-(1-s'))-\Theta(k)}{1-s'}\longrightarrow-\Theta'(k)
\]
as $s'\to1^-$. Combining this with \eqref{eq:second-order-proof-0},
\eqref{eq:second-order-Theta-derivative} and the definitions of $q$ and $h$, we
obtain \eqref{eq:second-order}.
\end{proof}

\subsection{The limit $s'\to0^+$}
In this subsection $k\ge1$, so that $s=k-1+s'\in[k-1,k)$ for every $s'\in[0,1)$.
If $k\ge2$, then $k-1\in(0,n)$ and, since $|x-y|^{-(k-1)}\in L^1_\mu$ by
\eqref{eq:second-order-uniform}, the representation formula \eqref{eq:surface-mass}
holds also for $s=k-1$ by Proposition~\ref{lem:measure-mass}.
If $k=1$, then $s'=0$ corresponds to $s=0\notin(0,n)$, so that
Definition~\ref{def:fractional-mass} does not apply; in this case we define
$\mathrm{M}_0(T_g)$ through \eqref{eq:surface-mass} with $s=0$, that is,
\begin{equation}\label{eq:mass-zero}
	\mathrm{M}_0(T_g):=\int_\Sigma\int_\Sigma g(x)\cdot g(y)\,d\mu(x,y)
	=\Big|\int_\Sigma g\,d\mathcal{H}^1\Big|^2 .
\end{equation}
With this convention, for every $k\ge1$ the representation formula
\eqref{eq:surface-mass} and the statement and proof of
Proposition~\ref{prop:first-variation} hold true also for $s=k-1$, i.e., $s'=0$.
Moreover, we will use that for every $s'\in(0,\frac12]$ and $r>0$,
\begin{equation}\label{eq:domination-s-zero}
	r^{-(k-1+s')}\le r^{-(k-1)}+r^{-(k-\frac12)},
\end{equation}
and the right-hand side, evaluated at $r=|x-y|$, belongs to $L^1_\mu$ by
\eqref{eq:second-order-uniform}.
\begin{theorem}\label{lem:limit-s-zero}
Let $k\ge1$ and let $g\colon\Sigma\to\Lambda_k(\R^n)$ be a bounded Borel function.
Then $T_g\in\mathcal{C}^k_{k-1}$ and
\begin{equation}\label{eq:limit-s-zero}
	\lim_{s'\to0^+}\mathrm{M}_{k-1+s'}(T_g)=\mathrm{M}_{k-1}(T_g).
\end{equation}
\end{theorem}
\begin{proof}
It follows from \eqref{eq:surface-mass}, \eqref{eq:domination-s-zero} and
dominated convergence.
\end{proof}

\begin{remark}
\rm
Let $E\subset\R^n$, $n\ge 3$, be a bounded set with smooth boundary,
oriented by its outer unit normal $\nu$. We will use the divergence
theorem and the identity
\[
-\Delta|z|^{2-n}=(n-2)\mathcal H^{n-1}(\mathbb S^{n-1})\delta_0.
\]
Denoting by $T_{\partial E}:=T_{\star\nu\,\mathcal H^{n-1}\llcorner\partial E}$
the tempered current associated with $\partial E$, 
we obtain
\[
\begin{aligned}
\mathrm M_{n-2}(T_{\partial E})
&=\int_{\partial E}\int_{\partial E}
\frac{\nu(x)\cdot\nu(y)}{|x-y|^{n-2}}\,d\mathcal H^{n-1}(x)
\,d\mathcal H^{n-1}(y)\\
&=-\int_E\int_E\Delta|x-y|^{2-n}\,dx\,dy\\
&=(n-2)\mathcal H^{n-1}(\mathbb S^{n-1})|E|.
\end{aligned}
\]
Therefore, in the case $k=n-1$, Theorem~\ref{lem:limit-s-zero}
is consistent with \cite{MS02} and, in fact, extends their result
to higher-dimensional tempered currents.
\end{remark}

\begin{theorem}\label{lem:first-variation-s-zero}
Let $k\ge1$  and let $X\in C^\infty_c(\R^n,\R^n)$. Then
\begin{equation}\label{eq:first-variation-s-zero}
	\lim_{s'\to0^+}\delta\mathrm{M}_{k-1+s'}(\Sigma)[X]=\delta\mathrm{M}_{k-1}(\Sigma)[X].
\end{equation}
\end{theorem}
\begin{proof}
By \eqref{eq:lie-derivative-divergence} and since
$|(x-y)\cdot(X(x)-X(y))|\le\|\nabla X\|_{L^\infty}|x-y|^2$, the integrands in
\eqref{eq:first-variation} with $s=k-1+s'$ are bounded by
$2k\|\nabla X\|_{L^\infty}|x-y|^{-(k-1+s')}$, and the claim follows from
\eqref{eq:domination-s-zero} and dominated convergence.
\end{proof}

\begin{theorem}\label{lem:derivative-s-zero}
Let $k\ge1$ and let $g\colon\Sigma\to\Lambda_k(\R^n)$ be a bounded Borel function.
Then
\begin{equation}\label{eq:derivative-s-zero}
	\lim_{s'\to0^+}\frac{\mathrm{M}_{k-1+s'}(T_g)-\mathrm{M}_{k-1}(T_g)}{s'}
	=-\int_\Sigma\int_\Sigma\frac{g(x)\cdot g(y)}{|x-y|^{k-1}}\,\log|x-y|\,d\mu(x,y).
\end{equation}
\end{theorem}
\begin{proof}
By \eqref{eq:surface-mass},
\begin{equation}\label{eq:quotient-s-zero}
	\frac{\mathrm{M}_{k-1+s'}(T_g)-\mathrm{M}_{k-1}(T_g)}{s'}
	=\int_\Sigma\int_\Sigma\frac{g(x)\cdot g(y)}{|x-y|^{k-1}}\,\frac{|x-y|^{-s'}-1}{s'}\,d\mu(x,y).
\end{equation}
For $r\in(0,\mathrm{diam}(\Sigma)]$ we have $\frac{r^{-s'}-1}{s'}\to-\log r$ as
$s'\to0^+$ and, by the mean value theorem,
$\big|\frac{r^{-s'}-1}{s'}\big|\le|\log r|\max\{1,r^{-\frac14}\}\le C\,r^{-\frac12}$
for $s'\in(0,\frac14]$. Hence the integrand in \eqref{eq:quotient-s-zero} is
bounded by $C\|g\|^2_{L^\infty}|x-y|^{-(k-\frac12)}$, which belongs to $L^1_\mu$ by
\eqref{eq:second-order-uniform}, and the claim follows by dominated convergence.
\end{proof}
\begin{remark}\rm
	Let $n=2$ and $\Sigma=\partial E$, with $E\subset\R^2$ bounded and open with $C^1$ boundary.
	By the divergence theorem and $\Delta\log|z|=2\pi\delta_0$,
	\begin{equation}\label{15122026_form1}
		-\int_{\partial E}\int_{\partial E}\nu(x)\cdot\nu(y)\,\log|x-y|\,d\mathcal{H}^1(x)\,d\mathcal{H}^1(y)
		=\int_E\int_E\Delta\log|x-y|\,dx\,dy=2\pi|E| .
	\end{equation}
		Since $\alpha=\frac{1}{\tilde s^2}$ in Proposition~\ref{prop:frac-perimeter} when $n=2$
	(see also \cite[Proposition~1.1]{CHKOP2025}), we have $\mathrm{M}_{s'}(\partial T_E)/s'=s'P_{s'}(E)$. Therefore
	by Theorem~\ref{lem:derivative-s-zero} combined with \eqref{15122026_form1}, we get $$\lim_{s'\to0^+}s'P_{s'}(E)=2\pi|E|=\mathcal{H}^1(\mathbb S^1)|E|,$$
	in agreement with \cite{MS02}.
\end{remark}

\section{Hodge decomposition 
}\label{sec:hodge}

In this section we establish a Hodge decomposition for tempered currents
with finite fractional quadratic mass. For related Hodge decomposition
results in the $L^p$ setting and for tempered currents, we refer to \cite{Troyanov2009}.
Throughout this section we assume $n\geq2$ and
$k\in\{1,\dots,n\}$.


For $\omega=\sum_{\alpha}\omega^\alpha\,dx^\alpha\in\mathcal{S}^{k+1}$ we
denote by $d^\star\omega\in\mathcal{S}^k$ its codifferential,
\begin{equation}\label{eq:codifferential-coord}
	d^\star\omega:=\sum_{\substack{\alpha\in I_{k+1,n}\\ \alpha=(i_1,\dots,i_{k+1})}}\ \sum_{j=1}^{k+1}(-1)^j\,
	\frac{\pa\omega^\alpha}{\pa x^{i_j}}\,dx^{i_1}\wedge\dots\wedge dx^{i_{j-1}}\wedge dx^{i_{j+1}}\wedge\dots\wedge dx^{i_{k+1}} .
\end{equation}
Or, equivalently, setting $\frac{\pa\omega}{\pa x^j} := \sum_\alpha \frac{\pa \omega^\alpha}{\pa x^j} dx^\alpha$, 
\begin{equation}\label{eq:codifferential}
	\langle d^\star\omega,v\rangle=-\sum_{j=1}^n\Big\langle\frac{\pa\omega}{\pa x^j},e_j\wedge v\Big\rangle
	\qquad\text{for every }v\in\Lambda_k(\R^n).
\end{equation}

\begin{definition}[$\star$-boundary]\label{def:star-boundary}
The $\star$-boundary of $T\in\mathcal{S}_k$ is the current $\pa^\star T\in\mathcal{S}_{k+1}$
defined by $\pa^\star T(\omega):=T(d^\star\omega)$ for $\omega\in\mathcal{S}^{k+1}$.
\end{definition}

\begin{lemma}\label{lem:fourier-star-boundary}
Let $T\in\mathcal{S}_k$ be such that $\mathscr{F}[T]$ is represented by a function
$\widehat T$. Then $\mathscr{F}[\pa^\star T]$ is represented by the function
$\widehat{\pa^\star T}(\xi)=2\pi i\,\xi\wedge\widehat T(\xi)$.
\end{lemma}

\begin{proof}
Let $\omega\in\mathcal{S}^{k+1}_\C$. Since $\pa_{\xi_j}\mathscr{F}[f]=\mathscr{F}[-2\pi i\,x_jf(x)]$,
by \eqref{eq:codifferential} we have
$$\langle d^\star\mathscr{F}[\omega](\xi),v\rangle=2\pi i\,\mathscr{F}_x\big[\langle\omega(x),x\wedge v\rangle\big](\xi)\quad \forall\; v\in\Lambda_k(\R^n).$$
Hence,
\[
\mathscr{F}[\pa^\star T](\omega)=T\big(d^\star\mathscr{F}[\omega]\big)
=2\pi i\int_{\R^n}\langle\omega(\xi),\xi\wedge\widehat T(\xi)\rangle\,d\xi .\qedhere
\]
\end{proof}

The Hodge decomposition
involves the weights $|\xi|^{\sigma-n}$ with $\sigma=s\pm2$, which may fall outside
$(0,n)$. For this reason we extend the notation of
Section~\ref{sec:quadratic-mass} as follows: for $\sigma\in(-2,n+2)$ we denote by
$\mathcal{C}^k_\sigma$ the space of currents $T\in\mathcal{S}_k$ such that
$\mathscr{F}[T]$ is represented by a function $\widehat T\in L^2_\sigma$. By
Theorem~\ref{thm:mass-characterization}, for $\sigma\in(0,n)$ this is the space of
Definition~\ref{def:fractional-mass}, and
$\mathrm{M}_\sigma(T)=c(\sigma,n)\|\widehat T\|_\sigma^2$.
\begin{lemma}\label{lem:weighted-tempered}
Let $\sigma\in(-2,n+2)$. Then the map $T\mapsto\widehat T$ is a linear bijection
from $\mathcal{C}^k_\sigma$ onto the space of functions $f\in L^2_\sigma$ such that
$f(-\xi)=\overline{f(\xi)}$ for a.e.\ $\xi\in\R^n$.
\end{lemma}
\begin{proof}
The map is injective, because $T(\omega)=\mathscr{F}[T](\mathscr{F}^{-1}[\omega])$,
and its image is contained in the stated space by \eqref{eq:fourier-real}. Let $f$
belong to that space. Since $n\ge2$, we have $n-\sigma>-2\ge-n$, so that
$\int|\varphi|^2|\xi|^{n-\sigma}\,d\xi<+\infty$ for every $\varphi\in\mathcal{S}^k_\C$,
and this integral is bounded by a continuous seminorm of $\varphi$. Hence, by
\eqref{eq:weak-pairing}, formula \eqref{eq:current-from-L2} defines a current
$T\in\mathcal{S}_k$, which is real valued since $f(-\xi)=\overline{f(\xi)}$, and
$\mathscr{F}[T]$ is represented by $f$.
\end{proof}
\begin{definition}\label{def:hodge-potentials}
Let $s\in(0,n)$ and $T\in\mathcal{C}^k_s$. We denote by $S_T\in\mathcal{S}_{k-1}$ and
$R_T\in\mathcal{S}_{k+1}$ the currents whose Fourier transforms are represented by
\begin{equation}\label{eq:hodge-potentials}
	\widehat{S_T}(\xi):=-\frac{i}{2\pi}\,\frac{\widehat T(\xi)\contr\xi^\flat}{|\xi|^2},
	\qquad
	\widehat{R_T}(\xi):=\frac{i}{2\pi}\,\frac{\xi\wedge\widehat T(\xi)}{|\xi|^2} .
\end{equation}
\end{definition}
The definition is well posed: the functions in \eqref{eq:hodge-potentials} satisfy
$f(-\xi)=\overline{f(\xi)}$, since $\widehat T$ does, and, by the third identity
in \eqref{eq:vector-ids},
\begin{equation}\label{eq:potential-bound}
	|\widehat{S_T}(\xi)|\le\frac{|\widehat T(\xi)|}{2\pi|\xi|},\qquad
	|\widehat{R_T}(\xi)|\le\frac{|\widehat T(\xi)|}{2\pi|\xi|},
\end{equation}
so that $\widehat{S_T},\widehat{R_T}\in L^2_{s+2}$. Hence, by
Lemma~\ref{lem:weighted-tempered}, $S_T\in\mathcal{C}^{k-1}_{s+2}$ and
$R_T\in\mathcal{C}^{k+1}_{s+2}$ are well defined.

\begin{theorem}\label{thm:hodge}
Let $s\in(0,n)$ and $T\in\mathcal{C}^k_s$. Then the currents
$S_T\in\mathcal{C}^{k-1}_{s+2}$ and $R_T\in\mathcal{C}^{k+1}_{s+2}$ of
Definition~\ref{def:hodge-potentials} satisfy
\begin{equation}\label{eq:hodge-decomposition}
	T=\pa^\star S_T+\pa R_T,\qquad\pa S_T=0,\qquad\pa^\star R_T=0,
\end{equation}
$\pa^\star S_T,\pa R_T\in\mathcal{C}^k_s$, and
\begin{equation}\label{eq:hodge-properties}
	\mathrm{M}_s(T)=\mathrm{M}_s(\pa^\star S_T)+\mathrm{M}_s(\pa R_T)
	=4\pi^2c(s,n)\big(\|\widehat{S_T}\|^2_{s+2}+\|\widehat{R_T}\|^2_{s+2}\big).
\end{equation}
\end{theorem}
\begin{proof}
By Lemmas~\ref{lem:fourier-boundary} and~\ref{lem:fourier-star-boundary} and by
\eqref{eq:hodge-potentials}, for a.e.\ $\xi\in\R^n$ we have
\begin{equation}\label{eq:hodge-fourier}
	\begin{gathered}
	\widehat{\pa^\star S_T}=\frac{\xi\wedge(\widehat T\contr\xi^\flat)}{|\xi|^2},\qquad
	\widehat{\pa R_T}=\frac{(\xi\wedge\widehat T)\contr\xi^\flat}{|\xi|^2},\\
	\widehat{\pa S_T}=-\frac{(\widehat T\contr\xi^\flat)\contr\xi^\flat}{|\xi|^2}=0,\qquad
	\widehat{\pa^\star R_T}=-\frac{\xi\wedge\xi\wedge\widehat T}{|\xi|^2}=0 ,
	\end{gathered}
\end{equation}
where we used the first identity in \eqref{eq:vector-ids} and $\xi\wedge\xi=0$.
Hence $\pa S_T=0$ and $\pa^\star R_T=0$, and, by the second identity in
\eqref{eq:vector-ids}, $\widehat{\pa^\star S_T}+\widehat{\pa R_T}=\widehat T$, that is,
$T=\pa^\star S_T+\pa R_T$. By \eqref{eq:hodge-fourier} and the third identity in
\eqref{eq:vector-ids},
\[
|\widehat{\pa^\star S_T}|^2=\frac{|\widehat T\contr\xi^\flat|^2}{|\xi|^2}
=4\pi^2|\xi|^2|\widehat{S_T}|^2,\qquad
|\widehat{\pa R_T}|^2=\frac{|\xi\wedge\widehat T|^2}{|\xi|^2}
=4\pi^2|\xi|^2|\widehat{R_T}|^2,
\]
and the sum of these two quantities is $|\widehat T|^2$. Multiplying by
$c(s,n)|\xi|^{s-n}$ and integrating, we obtain \eqref{eq:hodge-properties} and,
by Theorem~\ref{thm:mass-characterization}, $\pa^\star S_T,\pa R_T\in\mathcal{C}^k_s$.
\end{proof}
In the next two propositions we characterize the decomposition of
Theorem~\ref{thm:hodge}. We shall use that, by \eqref{eq:contr-adjoint}, for every
$\xi\in\R^n$, $a\in\Lambda_{k-1}(\C^n)$ and $b\in\Lambda_{k+1}(\C^n)$,
\begin{equation}\label{eq:hodge-orthogonality}
	|\xi\wedge a+b\contr\xi^\flat|^2=|\xi\wedge a|^2+|b\contr\xi^\flat|^2 ,
\end{equation}
since $(\xi\wedge a)\cdot\overline{(b\contr\xi^\flat)}=(\xi\wedge\xi\wedge a)\cdot\bar b=0$.
\begin{proposition}\label{prop:char-decomposition}
Let $s\in(0,n)$ and $T\in\mathcal{S}_k$. Then $T\in\mathcal{C}^k_s$ if and only if
there exist $S\in\mathcal{C}^{k-1}_{s+2}$ and $R\in\mathcal{C}^{k+1}_{s+2}$ such that
$T=\pa^\star S+\pa R$.
\end{proposition}
\begin{proof}
One implication follows from Theorem~\ref{thm:hodge}. Conversely, let $S$ and $R$
be as in the statement. By Lemmas~\ref{lem:fourier-boundary}
and~\ref{lem:fourier-star-boundary}, $\mathscr{F}[T]$ is represented by
$\widehat T=2\pi i\,(\xi\wedge\widehat S-\widehat R\contr\xi^\flat)$, and, by
\eqref{eq:hodge-orthogonality} and \eqref{eq:vector-ids},
\begin{equation}\label{eq:char-decomposition-proof}
	|\widehat T|^2=4\pi^2\big(|\xi\wedge\widehat S|^2+|\widehat R\contr\xi^\flat|^2\big)
	\le4\pi^2|\xi|^2\big(|\widehat S|^2+|\widehat R|^2\big).
\end{equation}
Multiplying by $|\xi|^{s-n}$ and integrating, we get
$\|\widehat T\|^2_s\le4\pi^2\big(\|\widehat S\|^2_{s+2}+\|\widehat R\|^2_{s+2}\big)<+\infty$,
and the claim follows from Theorem~\ref{thm:mass-characterization}.
\end{proof}
\begin{proposition}\label{prop:minimality}
Let $s\in(0,n)$ and $T\in\mathcal{C}^k_s$. Then $(S_T,R_T)$ is the unique minimizer
of
\begin{equation}\label{eq:minimality}
	\min\Big\{\|\widehat S\|^2_{s+2}+\|\widehat R\|^2_{s+2}:\ S\in\mathcal{C}^{k-1}_{s+2},\
	R\in\mathcal{C}^{k+1}_{s+2},\ T=\pa^\star S+\pa R\Big\}.
\end{equation}
\end{proposition}
\begin{proof}
Let $(S,R)$ be admissible in \eqref{eq:minimality}. By
Lemmas~\ref{lem:fourier-boundary} and~\ref{lem:fourier-star-boundary},
\eqref{eq:vector-ids} and the identity in \eqref{eq:char-decomposition-proof}, for
a.e.\ $\xi\in\R^n$ we have
\[
\begin{split}
|\widehat T|^2&=4\pi^2|\xi|^2\big(|\widehat S|^2+|\widehat R|^2\big)
-4\pi^2\big(|\widehat S\contr\xi^\flat|^2+|\xi\wedge\widehat R|^2\big)\\
&=4\pi^2|\xi|^2\big(|\widehat S|^2+|\widehat R|^2\big)-|\widehat{\pa S}|^2-|\widehat{\pa^\star R}|^2 .
\end{split}
\]
In particular, $\pa S\in\mathcal{C}^{k-2}_s$ and $\pa^\star R\in\mathcal{C}^{k+2}_s$. Multiplying by
$c(s,n)|\xi|^{s-n}$, integrating and using \eqref{eq:hodge-properties}, we obtain
\begin{equation}\label{eq:minimality-identity}
	\begin{split}
	4\pi^2c(s,n)\big(\|\widehat S\|^2_{s+2}+\|\widehat R\|^2_{s+2}\big)
	&=4\pi^2c(s,n)\big(\|\widehat{S_T}\|^2_{s+2}+\|\widehat{R_T}\|^2_{s+2}\big)
	\\&\quad+\mathrm{M}_s(\pa S)+\mathrm{M}_s(\pa^\star R).
	\end{split}
\end{equation}
Hence $(S_T,R_T)$ is a minimizer. If $(S,R)$ is another minimizer, then
\eqref{eq:minimality-identity} gives $\pa S=0$ and $\pa^\star R=0$. Setting
$P:=S-S_T$ and $Q:=R-R_T$, we have $\pa^\star P+\pa Q=0$, $\pa P=0$ and
$\pa^\star Q=0$; therefore, by \eqref{eq:hodge-orthogonality} and
\eqref{eq:vector-ids},
\[
0=|\xi\wedge\widehat P-\widehat Q\contr\xi^\flat|^2
=|\xi\wedge\widehat P|^2+|\widehat P\contr\xi^\flat|^2+|\widehat Q\contr\xi^\flat|^2+|\xi\wedge\widehat Q|^2
=|\xi|^2\big(|\widehat P|^2+|\widehat Q|^2\big),
\]
where we used that $\widehat P\contr\xi^\flat=0$ and $\xi\wedge\widehat Q=0$. Hence
$\widehat P=\widehat Q=0$, that is, $S=S_T$ and $R=R_T$.
\end{proof}

\begin{example}[Closed curves in $\mathbb R^3$]\label{ecompa}
\rm
Let $\Gamma\subset\mathbb R^3$ be a smooth, closed, oriented, embedded curve, and
let $\gamma$ be the associated $1$-current; fix $s\in(0,1)$, so that $\gamma\in\mathcal C^1_s$. Identifying
$\Lambda_2(\mathbb R^3)$ with $\mathbb R^3$ through the Hodge star
operator $*:\Lambda_2(\mathbb R^3)\to\Lambda_1(\mathbb R^3)
\simeq\mathbb R^3$, we set $\psi_\gamma:=*R_\gamma$, where
$R_\gamma$ is the Hodge potential introduced in
Definition~\ref{def:hodge-potentials}. Since $\partial\gamma=0$,
we have $S_\gamma=0$, and the Hodge decomposition gives
\[
\gamma=\partial R_\gamma,
\qquad
\operatorname{curl}\psi_\gamma=\gamma.
\]
Moreover, the Fourier representation of $\psi_\gamma$ reads
\[
\widehat{\psi_\gamma}(\xi)
=\frac{i}{2\pi}
\frac{\xi\times\widehat\gamma(\xi)}{|\xi|^2}.
\]
In particular,
\[
\operatorname{div}\psi_\gamma=0
\qquad\text{in }\mathcal D'(\mathbb R^3),
\]
since $\xi\cdot(\xi\times\widehat\gamma(\xi))=0$.

Let $\Sigma$ be a smooth, compact, embedded, oriented surface such that
$\partial\Sigma=\Gamma$, and denote by $\nu_\Sigma$ its oriented
unit normal. Since $\operatorname{curl}\psi_\gamma=0$ in
$\mathbb R^3\setminus\Gamma$, the field $\psi_\gamma$ locally
admits a scalar potential in this open set. Choosing a branch cut
along $\Sigma$, we can represent this potential by a function
$u\in BV_{\mathrm{loc}}(\mathbb R^3)\cap W^{1,1}_{\mathrm{loc}}(\mathbb R^3\setminus\Sigma)$
such that
\[
\psi_\gamma=\nabla u
\qquad\text{in }\mathbb R^3\setminus\Sigma,
\]
with jump condition
\[
[u]:=u^+-u^-=-1
\qquad\mathcal H^2\text{-a.e. on }\Sigma.
\]
Explicitly, $u:=\operatorname{div}\big(G*(\nu_\Sigma\mathcal H^2\llcorner\Sigma)\big)$ with
$G(x)=\frac1{4\pi|x|}$: since $\nabla\operatorname{div}=\Delta+\operatorname{curl}\operatorname{curl}$
and $\operatorname{curl}(\nu_\Sigma\mathcal H^2\llcorner\Sigma)=\gamma$, we get
$Du=\psi_\gamma\mathcal L^3-\nu_\Sigma\mathcal H^2\llcorner\Sigma$, also if $\Sigma$ has positive genus.
Indeed, in the distributional sense,
\[
Du=\nabla^a u\,\mathcal L^3
+[u]\nu_\Sigma\,\mathcal H^2\llcorner\Sigma,
\]
where $\nabla^a u$ denotes the classical gradient of $u$ in
$\mathbb R^3\setminus\Sigma$, extended almost everywhere to
$\mathbb R^3$. In particular, $Du$ has no Cantor part and no
jump part outside $\Sigma$. Thus, since
$\operatorname{curl}Du=0$ and
$\operatorname{curl}(\nu_\Sigma\,\mathcal H^2\llcorner\Sigma)=\gamma$ by
Stokes' theorem with the chosen orientation,
\[
\operatorname{curl}\psi_\gamma
=-\operatorname{curl}\big(
[u]\nu_\Sigma\,\mathcal H^2\llcorner\Sigma
\big)
=\gamma.
\]
The fractional quadratic mass of $\gamma$ can
be expressed in terms of $\psi_\gamma$ as
\[
\begin{aligned}
\mathrm M_s(\gamma)
&=4\pi^2c(s,3)\int_{\mathbb R^3}
|\widehat{\psi_\gamma}(\xi)|^2|\xi|^{s-1}\,d\xi\\
&=4\pi^2c(s,3)
[\psi_\gamma]_{\dot H^{-\frac{1-s}{2}}}^2,
\end{aligned}
\]
where $[f]^2_{\dot H^{-\sigma}}:=\int_{\mathbb R^3}|\xi|^{-2\sigma}|\widehat f(\xi)|^2\,d\xi$ for $\sigma>0$.
Let $\mathcal A_\Sigma$ be the class of functions
$v\in BV_{\mathrm{loc}}(\mathbb R^3)\cap W^{1,1}_{\mathrm{loc}}(\mathbb R^3\setminus\Sigma)$
such that $[v]=-1$ $\mathcal H^2$-a.e.\ on $\Sigma$ and
$*^{-1}\nabla^a v\,\mathcal L^3\in\mathcal C^2_{s+2}$, so that
$Dv=\nabla^a v\,\mathcal L^3-\nu_\Sigma\,\mathcal H^2\llcorner\Sigma$.
For every $v\in\mathcal A_\Sigma$, the argument above gives
$\operatorname{curl}\nabla^a v=\gamma$, so that the pair
$(0,*^{-1}\nabla^a v)$ is admissible in \eqref{eq:minimality}. Since
$\nabla^a u=\psi_\gamma$ and $u\in\mathcal A_\Sigma$,
Proposition~\ref{prop:minimality} yields
\[
\mathrm M_s(\gamma)
=4\pi^2c(s,3)
\min_{v\in\mathcal A_\Sigma}
[\nabla^a v]_{\dot H^{-\frac{1-s}{2}}}^2.
\]
Moreover, by the uniqueness in Proposition~\ref{prop:minimality},
every minimizer $v$ satisfies $\nabla^a v=\psi_\gamma$, hence $v-u$ belongs to
$W^{1,1}_{\mathrm{loc}}(\mathbb R^3\setminus\Sigma)$, has no jump across $\Sigma$
and has zero gradient; since $\mathbb R^3\setminus\Sigma$ is connected, $v-u$ is
constant. Thus the minimizing potential is unique up to additive constants and
is independent of $s$.

Finally, the fixed $BV_{\mathrm{loc}}$ representative $u$ is harmonic in
$\mathbb R^3\setminus\Sigma$. More generally, every single-valued branch $v$
of the multivalued potential is harmonic on its domain. Indeed, if
$U\Subset\mathbb R^3\setminus\Gamma$ is an open set on which such a branch
can be chosen, then $\nabla v=\psi_\gamma$, and hence
\[
\Delta v=\operatorname{div}\psi_\gamma=0
\qquad\text{in }\mathcal D'(U).
\]
The fixed representative $u$ has the prescribed jump across the artificial
branch cut $\Sigma$ and is therefore not harmonic, as a distribution, across
$\Sigma\setminus\Gamma$.
\end{example}

\begin{remark}[Comparison with \cite{CFP26}]\label{recompa}
\rm
A related approach to the study of codimension-two area is developed
in~\cite{CFP26}, where the authors consider $\mathbb S^1$-valued maps
with prescribed topological singularities and minimize a fractional
Sobolev energy. In our setting, referring to the Example \ref{ecompa} above, the scalar potential $u$ can be
regarded as a real-valued lifting of the corresponding
$\mathbb S^1$-valued map
\[
v:=e^{2\pi i u}\colon\mathbb R^3\setminus\Gamma\to\mathbb S^1.
\]
Thus, our approach can be viewed as a linear, real-valued
counterpart of the circle-valued formulation in~\cite{CFP26}.
\end{remark}

\section{Kelvin-type problems
}\label{sec:kelvin}

Let $s\in(0,n)$, with $n\ge2$, and let $k\in\{1,\dots,n\}$. Given
$B\in\mathcal{C}^{k-1}_{s-2}$ with $\pa B=0$, we consider the Kelvin-type problem
\begin{equation}\label{eq:kelvin-problem}
	\min\big\{\mathrm{M}_s(T):\ T\in\mathcal{S}_k,\ \pa T=B\big\}.
\end{equation}
\begin{theorem}\label{thm:kelvin}
Let $s\in(0,n)$ and let $B\in\mathcal{C}^{k-1}_{s-2}$ be such that $\pa B=0$. Then
problem \eqref{eq:kelvin-problem} has a unique solution $T_B\in\mathcal{C}^k_s$.
Moreover, $\pa^\star T_B=0$,
\begin{equation}\label{eq:kelvin-solution}
	\widehat{T_B}(\xi)=\frac{i}{2\pi}\,\frac{\xi\wedge\widehat B(\xi)}{|\xi|^2}
	\qquad\text{and}\qquad
	\mathrm{M}_s(T_B)=\frac{c(s,n)}{4\pi^2}\,\|\widehat B\|^2_{s-2} .
\end{equation}
\end{theorem}
\begin{proof}
The function $f(\xi)=\frac{i}{2\pi}\,\frac{\xi\wedge\widehat B(\xi)}{|\xi|^2}$ 
satisfies $f(-\xi)=\overline{f(\xi)}$ and, by
\eqref{eq:vector-ids}, $|f(\xi)|\le|\widehat B(\xi)|/(2\pi|\xi|)$, so that
\begin{equation}\label{eq:kelvin-proof-1}
	\|f\|^2_s\le\frac{1}{4\pi^2}\,\|\widehat B\|^2_{s-2}<+\infty .
\end{equation}
By Lemma~\ref{lem:weighted-tempered}, there exists $T_B\in\mathcal{C}^k_s$ with
$\widehat{T_B}=f$. Since $\pa B=0$, Lemma~\ref{lem:fourier-boundary} gives
$\widehat B\contr\xi^\flat=0$ a.e.; hence, by Lemma~\ref{lem:fourier-boundary} and
the second identity in \eqref{eq:vector-ids},
\begin{equation}\label{eq:kelvin-proof-2}
	\widehat{\pa T_B}=\frac{(\xi\wedge\widehat B)\contr\xi^\flat}{|\xi|^2}
	=\widehat B-\frac{\xi\wedge(\widehat B\contr\xi^\flat)}{|\xi|^2}=\widehat B ,
\end{equation}
that is, $\pa T_B=B$. Moreover, by Lemma~\ref{lem:fourier-star-boundary},
$\widehat{\pa^\star T_B}=-\xi\wedge\xi\wedge\widehat B/|\xi|^2=0$, that is,
$\pa^\star T_B=0$.

\medskip 

Let $T\in\mathcal{C}^k_s$. By
Lemmas~\ref{lem:fourier-boundary} and~\ref{lem:fourier-star-boundary} and the third
identity in \eqref{eq:vector-ids},
\begin{equation}\label{eq:kelvin-proof-3}
	|\widehat{\pa^\star T}(\xi)|^2+|\widehat{\pa T}(\xi)|^2=4\pi^2|\xi|^2|\widehat T(\xi)|^2
	\qquad\text{for a.e. }\xi\in\R^n.
\end{equation}
Multiplying by $|\xi|^{s-2-n}$ and integrating, we obtain
\begin{equation}\label{eq:kelvin-proof-4}
	\mathrm{M}_s(T)=c(s,n)\|\widehat T\|^2_s
	=\frac{c(s,n)}{4\pi^2}\big(\|\widehat{\pa^\star T}\|^2_{s-2}+\|\widehat{\pa T}\|^2_{s-2}\big).
\end{equation}
If, in addition, $\pa T=B$, then
$\mathrm{M}_s(T)\ge\frac{c(s,n)}{4\pi^2}\|\widehat B\|^2_{s-2}=\mathrm{M}_s(T_B)$, where
the last equality follows from \eqref{eq:kelvin-proof-4} applied to $T_B$. Hence
$T_B$ is a minimizer, and the value of the minimum is the one in
\eqref{eq:kelvin-solution}. If $T$ is another minimizer, then $\mathrm{M}_s(T)<+\infty$,
and \eqref{eq:kelvin-proof-4} gives $\pa^\star T=0$. The current $D:=T-T_B$ satisfies
$\pa D=0$ and $\pa^\star D=0$, hence $\widehat D=0$ by \eqref{eq:kelvin-proof-3},
that is, $T=T_B$.
\end{proof}

   \appendix

\appendix

\section{On the role of Gaussian weights in Definition~\ref{def:fractional-mass}}
\label{sec:example}

The following example shows that the Gaussian weights
$e^{-4\varepsilon\pi^2|x|^2}$ in Definition~\ref{def:fractional-mass}
cannot be omitted. We construct a current $T\in\mathcal C^1_s$
such that, for every sufficiently small $t>0$, both the positive
and negative parts of
\[
(x,y)\longmapsto
\frac{F_t(x)\cdot F_t(y)}{|x-y|^s}
\]
have infinite integral on $\mathbb R^2\times\mathbb R^2$.
Thus, the finiteness of $\mathrm M_s(T)$ relies on cancellations
that are not captured by absolute integrability.

\begin{example}\label{ex:regularization}
Let $n=2$, $k=1$ and $s\in(0,1)$. There exist
$T\in\mathcal S_1$ and $t_0>0$ such that, denoting by $F_t$ the
function associated with $T$ by Lemma~\ref{lem:heat-current} for every $t\in(0,t_0]$,
\begin{align}
    &\mathrm M_s(T)<+\infty, \label{eq:example-finite-mass}\\
    &\int_{\mathbb R^2}\int_{\mathbb R^2}
    \frac{(F_t(x)\cdot F_t(y))^+}{|x-y|^s}\,dx\,dy=+\infty,
    \label{eq:example-positive-part}\\
    &\int_{\mathbb R^2}\int_{\mathbb R^2}
    \frac{(F_t(x)\cdot F_t(y))^-}{|x-y|^s}\,dx\,dy=+\infty .
    \label{eq:example-negative-part}
\end{align}
\end{example}

\begin{figure}[ht]
    \centering
    \begin{tikzpicture}[scale=0.7,>=latex]
        \foreach \x in {0,3,5,10,12,14}
            \fill[gray!35] (\x-0.25,-0.25) rectangle (\x+0.25,0.25);

        \foreach \x in {1,4,6,11,13,15}
            \draw[gray,pattern=north east lines,pattern color=gray]
            (\x-0.25,-0.25) rectangle (\x+0.25,0.25);

        \draw[dashed,gray] (-0.9,0) -- (17.4,0)
            node[right,black] {$x_1$};

        \foreach \x/\w in {0/1.8pt,3/1.2pt,5/1.2pt,10/0.7pt,12/0.7pt,14/0.7pt}
            \draw[->,line width=\w] (\x,-0.5) -- (\x,0.5);

        \foreach \x/\w in {1/1.8pt,4/1.2pt,6/1.2pt,11/0.7pt,13/0.7pt,15/0.7pt}
            \draw[->,line width=\w] (\x,0.5) -- (\x,-0.5);

        \foreach \a/\b/\h in {0/1/1,3/6/2,10/15/3}
        {
            \draw (\a-0.25,0.8) -- (\a-0.25,0.95)
                  -- (\b+0.25,0.95) -- (\b+0.25,0.8);
            \node[above] at ({(\a+\b)/2},0.95) {\small $h=\h$};
        }

        \node at (16.6,0.5) {$\cdots$};

        \draw[<->] (1,-0.95) -- (3,-0.95)
            node[midway,below] {\small $2$};
        \draw[<->] (6,-0.95) -- (10,-0.95)
            node[midway,below] {\small $4$};
        \draw[<->] (12,-0.95) -- (13,-0.95)
            node[midway,below] {\small $1$};

        \node[left] at (-0.05,0.45) {\small $S_{1,0}$};
        \draw[gray] (-0.25,-0.25) -- (-0.6,-0.6)
            node[below left,black,inner sep=1pt] {\small $U_{1,0}$};
    \end{tikzpicture}
    \caption{The first three groups of segments in the construction of Example~\ref{ex:regularization}.}
    \label{fig:example-regularization}
\end{figure}
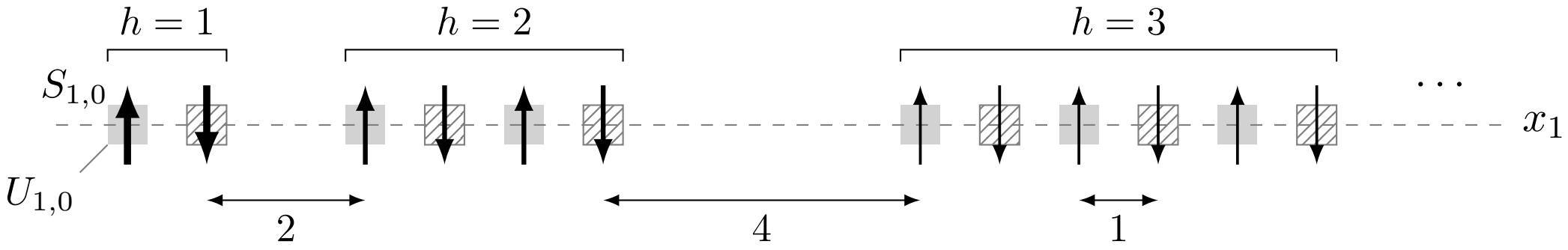

\begin{proof}
We divide the proof into three steps.

\medskip
\noindent
\textit{Step 1: Construction of $T$ and finite mass.}

Fix $\gamma\in(1,\frac{3-s}{2})$ and, for every $h\in\N$,  set
\[
a_h:=h^{-\gamma},\qquad P_1:=0,\qquad
P_{h+1}:=P_h+2h-1+2^h.
\]
For $j=0,\dots,2h-1$, let
\[
x_{h,j}:=P_h+j,\qquad
S_{h,j}:=\{x_{h,j}\}\times[-\tfrac12,\tfrac12].
\]
The segments form the $h$-th group (see
Figure~\ref{fig:example-regularization}), and satisfy
\begin{equation}\label{eq:example-gap}
|x_{h,j}-x_{h',j'}|\geq2^{h'-1}
\qquad\text{if }h<h'.
\end{equation}
Set $T_{h,j}:=T_{e_2\mathcal H^1\llcorner S_{h,j}}$ and define
\[
T:=\sum_{h=1}^\infty a_h\sum_{j=0}^{2h-1}(-1)^jT_{h,j},
\qquad
T_m:=\sum_{h=1}^m a_h\sum_{j=0}^{2h-1}(-1)^jT_{h,j}.
\]
Since $|x|\geq P_h$ on $S_{h,j}$ and $1+P_h\geq2^{h-1}$,
$
|T_{h,j}(\omega)|\leq2^{1-h}\|\omega\|_{1,0};
$
hence $T\in\mathcal S_1$ and $T_m\overset{*}{\rightharpoonup}T$.
Set
\[
\mathcal J(r):=
\int_{-\frac12}^{\frac12}\int_{-\frac12}^{\frac12}
\frac{du\,dv}{(r^2+(u-v)^2)^{s/2}}.
\]
The function $\mathcal J$ is nonincreasing,
$\mathcal J(r)\leq r^{-s}$ for $r>0$, and
$\mathcal J(0)=2/((1-s)(2-s))$. By
Proposition~\ref{lem:measure-mass},
\[
\mathrm M_s(T_m)=
\sum_{h,h'=1}^m a_ha_{h'}
\sum_{j,j'}(-1)^{j+j'}
\mathcal J(|x_{h,j}-x_{h',j'}|),
\]
where the inner sums run over the corresponding groups.

For $h=h'$, the inner sum equals
\[
2h\mathcal J(0)+
2\sum_{d=1}^{2h-1}(-1)^d(2h-d)\mathcal J(d),
\]
whose absolute value is bounded by $6h\mathcal J(0)$,
by the alternating-series estimate. For $h<h'$, its absolute
value is bounded, by \eqref{eq:example-gap}, by
$4hh'2^{-(h'-1)s}$. Consequently,
\[
\sup_m\mathrm M_s(T_m)
\leq
6\mathcal J(0)\sum_{h=1}^\infty h^{1-2\gamma}
+8\sum_{h'=2}^\infty
\frac{h'^{2-\gamma}}{2^{(h'-1)s}}
<+\infty.
\]
The lower semicontinuity of $\mathrm M_s$
(Lemma~\ref{lem:lsc}) gives $T\in\mathcal C^1_s$.

\medskip
\noindent
\textit{Step 2: A lower bound for $F_t$.}

For $t\in(0,1]$, Lemma~\ref{lem:heat-current} gives
$F_t=F_{t,2}e_2$, with
\begin{equation}\label{eq:example-Ft}
F_{t,2}(x)=\frac{H_t(x_2)}{4\pi t}
\sum_{h=1}^\infty a_h\sum_{j=0}^{2h-1}
(-1)^jG_t(x_{h,j}-x_1),
\end{equation}
where
\[
H_t(\tau):=\int_{-\frac12}^{\frac12}
e^{-(v-\tau)^2/(4t)}\,dv,\qquad
G_t(\tau):=e^{-\tau^2/(4t)}.
\]
Consider
\[
U_{h,j}:=[x_{h,j}-\tfrac14,x_{h,j}+\tfrac14]
\times[-\tfrac14,\tfrac14].
\]
For $x\in U_{h,j}$, the main term satisfies
\[
H_t(x_2)\geq e^{-9/(64t)},\qquad
G_t(x_{h,j}-x_1)\geq e^{-1/(64t)}.
\]
The remaining segments in the same group contribute at most
\[
\sum_{j'\ne j}G_t(x_{h,j'}-x_1)
\leq C(t)e^{-1/(64t)},\qquad
C(t):=\frac{2e^{-1/(8t)}}{1-e^{-1/(4t)}}.
\]
Moreover, using \eqref{eq:example-gap}, $a_{h'}\leq1$ and
$t\leq1$, the other groups contribute at most
\[
\sum_{h'\ne h}a_{h'}\sum_{j'=0}^{2h'-1}
G_t(x_{h',j'}-x_1)
\leq c_0h^\gamma e^{-h/(64t)}
a_he^{-1/(64t)},
\]
where
\[
c_0:=\sum_{h'\geq1}2h'e^{-4^{h'-2}/8}.
\]
Since $C(t)\to0$ and
$\sup_{h\geq1}h^\gamma e^{-h/(64t)}\to0$ as $t\to0^+$,
we can choose $t_0>0$ such that the sum of these two error
terms is at most $\frac12e^{-1/(64t)}$ for
$t\in(0,t_0]$. Thus, setting
\[
\widetilde K(t):=\frac1{8\pi t}e^{-10/(64t)},
\]
we obtain
\begin{equation}\label{eq:example-estimate}
(-1)^jF_{t,2}(x)\geq a_h\widetilde K(t)
\qquad\text{for }x\in U_{h,j},\quad t\in(0,t_0].
\end{equation}

\medskip
\noindent
\textit{Step 3: Divergence of the positive and negative parts.}

Fix $t\in(0,t_0]$. If $|j-j'|=2\ell$, with
$1\leq\ell\leq h-1$, estimate \eqref{eq:example-estimate}
implies
\[
F_t(x)\cdot F_t(y)\geq a_h^2\widetilde K(t)^2,
\qquad
|x-y|\leq2\sqrt3\,\ell,
\]
for $(x,y)\in U_{h,j}\times U_{h,j'}$.
Counting these pairs and using
$\mathcal H^2(U_{h,j})=1/4$, we get
\[
\begin{aligned}
&\int_{\mathbb R^2}\int_{\mathbb R^2}
\frac{(F_t(x)\cdot F_t(y))^+}{|x-y|^s}\,dx\,dy\\
&\qquad\geq
\frac{\widetilde K(t)^2}{4(2\sqrt3)^s}
\sum_{h=2}^\infty a_h^2
\sum_{\ell=1}^{h-1}\frac{h-\ell}{\ell^s}\\
&\qquad\geq
\frac{\widetilde K(t)^2}{24(2\sqrt3)^s}
\sum_{h=2}^\infty h^{2-s-2\gamma}
=+\infty,
\end{aligned}
\]
since $2-s-2\gamma>-1$.

The same argument, using pairs with $j-j'$ odd, gives
\eqref{eq:example-negative-part}, because the scalar products
are then negative. This completes the proof.
\end{proof}

 \section*{Acknowledgments} 
 A.\ Kubin was supported by the Academy of Finland grant 347550 and by the FNRS through the MIS-Ulysse project F.6002.25.

\end{document}